%% file: p-free-comparison.tex
\documentclass[letterpaper]{article}

\usepackage{amsfonts}
\usepackage{amsmath}
\usepackage{amssymb}
\usepackage{amsthm}
\usepackage{thmtools}
\usepackage{float}
\usepackage{mathrsfs}
\usepackage{mathtools}
\usepackage{tikz}
\usepackage{enumitem}
\usepackage{graphicx}
\usepackage{authblk}
\usepackage{longtable}
\usepackage{array}
\usepackage{booktabs}
\usepackage{xurl}

\usepackage[hypertexnames=false]{hyperref}
\usepackage[capitalise,noabbrev]{cleveref}

\usepackage{orcidlink}

\usepackage[style = numeric, doi = true, isbn = true, url = true, minnames = 99, maxnames = 99]{biblatex}
\AtEveryBibitem{
    \clearfield{urlyear}
    \clearfield{urlmonth}
    \clearfield{note}
    \clearfield{eprint}
}
\DeclareSourcemap{
  \maps[datatype=bibtex]{
    \map{
      \step[fieldsource=doi,final]
      \step[fieldset=url,null]
      \step[fieldset=isbn,null]
    }
  }
}

\declaretheorem[name=Theorem, numberwithin=section]{theorem}
\declaretheorem[name=Lemma, sharenumber=theorem]{lemma}

\declaretheorem[name=Corollary, sharenumber=theorem]{corollary}

\declaretheorem[name=Definition, style=definition, sharenumber=theorem]{definition}
\declaretheorem[name=Open Problem, style=definition, sharenumber=theorem]{problem}

\crefname{theorem}{Theorem}{Theorems}
\crefname{lemma}{Lemma}{Lemmas}
\crefname{proposition}{Proposition}{Propositions}
\crefname{corollary}{Corollary}{Corollaries}
\crefname{observation}{Observation}{Observations}
\crefname{definition}{Definition}{Definitions}
\crefname{problem}{Open Problem}{Open Problems}

\DeclareMathOperator{\pf}{pf}
\DeclareMathOperator{\out}{o}
\DeclareMathOperator{\outL}{o_L}
\DeclareMathOperator{\outR}{o_R}
\DeclareMathOperator{\rtip}{r}
\DeclareMathOperator{\ltip}{\ell}
\DeclareMathOperator{\ntip}{n}
\DeclareMathOperator{\stepFn}{step}

\newcommand{\leanrepo}{https://github.com/combinatorial-game-theory/lean-formalisation}
\newcommand{\leanrev}{f15d805f1910137247fa98132d719d5411622bf3}
\newcommand{\leandocs}{https://lean.cgt.tools}
\newcommand{\leanlitpage}{\leandocs/CGT/Literature/RecursiveComparisonAndCanonicalFormsForInvertibleSubgroupsOfBlockingUniverses.html}
\newcommand{\leanlitns}{RecursiveComparisonAndCanonicalFormsForInvertibleSubgroupsOfBlockingUniverses}

\newcommand{\notRightEnd}{\substack{\text{\rotatebox[origin=c]{205}{$\scriptscriptstyle\rightarrow$}}\\[-0.4ex]\text{\rotatebox[origin=c]{335}{$\scriptscriptstyle\rightarrow$}}}}
\newcommand{\notLeftEnd}{\substack{\text{\rotatebox[origin=c]{335}{$\scriptscriptstyle\rightarrow$}}\\[-0.5ex]\text{\rotatebox[origin=c]{205}{$\scriptscriptstyle\rightarrow$}}}}

\NewDocumentCommand{\mailicon}{}{%
  \tikz[baseline=0pt,line width=0.45pt,line join=round,line cap=round]{%
    \draw (0,0) rectangle (7.4pt,5.4pt);%
    \draw (0,5.4pt) -- (3.7pt,2.3pt) -- (7.4pt,5.4pt);%
  }%
}

\newcounter{authcount}
\NewDocumentCommand{\authDetails}{m m m o}{%
  \stepcounter{authcount}%
  \IfNoValueTF{#4}{%
    \author[\arabic{authcount}]%
  }{%
    \author[#4]%
  }{%
    \mbox{#1\,$^{\textrm{\href{mailto:#2}{\mailicon}}%
    \IfBlankF{#3}{\mkern2mu\mbox{\footnotesize\orcidlink{#3}}\mkern1.5mu}}$}%
  }%
}

\title{Recursive Comparison and Canonical Forms for Invertible Subgroups of Blocking Universes}

\authDetails{Svenja Huntemann\thanks{Author's research is supported in part by the Natural Sciences and Engineering Research Council of Canada grant 2022-04273}}{svenja.huntemann@msvu.ca}{0000-0001-6808-2469}[1]
\authDetails{Tomasz Maciosowski}{tmaciosowski@mun.ca}{0009-0000-7485-0786}[2]
\authDetails{Rebecca Milley}{rebeccamilley@mun.ca}{0000-0001-8091-8572}[2]

\affil[1]{\,Mount Saint Vincent University, Canada}
\affil[2]{\,Memorial University of Newfoundland, Canada}

\date{}

\begin{document}
\maketitle

\begin{abstract}
  \noindent%
  In mis\`ere play, where the player who cannot move wins, games are usually compared modulo a ``universe'' --- a set of games with certain closure properties.
  Modulo a universe, the order is decided by a recursive comparison test, which combines the ``maintenance'' condition known from normal play with a ``proviso'' on games in which one player has no move.
  In ``blocking'' universes, the $\mathscr{P}$-free games (those in which no subposition is a win for the second player) are invertible and closed under addition.
  The $\mathscr{P}$-free games do not form a universe, and maintenance is not necessary for comparison modulo the $\mathscr{P}$-free games, so the test does not apply.
  We show that every pair of $\mathscr{P}$-free games can be replaced by an equal pair for which the test is valid, and obtain a recursive comparison test modulo the $\mathscr{P}$-free games of any blocking universe containing the integers.
  Each equivalence class has a unique, smallest representative and we give a reduction procedure for finding this canonical form.
  All of the results have been formalised and verified in Lean.
\end{abstract}

\section{Introduction}

Combinatorial Game Theory is the study of two-player games with no randomness or hidden information.
Formally, a game $G = \left\{ G^{\mathcal{L}} \mid G^{\mathcal{R}} \right\}$ is a pair of sets of moves where $G^{\mathcal{L}}$ is the set of moves of the Left player and $G^{\mathcal{R}}$ is the set of moves of the Right player.
In this paper, we study combinatorial games under mis\`ere play, where the player who cannot move wins.
We assume that the reader is familiar with normal play~\cite{siegel:CombinatorialGameTheory:2013}.
In normal play, the games form a group under addition, but changing the winning condition breaks this structure.
In mis\`ere play, no non-zero game has an inverse.
Apart from the winning condition, the basic definitions, such as sums and outcomes, are the same as in normal play, except that we write $\overline{G}$ for the conjugate (normal play negation) of $G$, since it is not always an inverse in mis\`ere play.
All games are short, and $\mathcal{M}$ denotes the set of all games.
Integers are the games given by their normal play canonical forms, and we write $\overline{n}$ for the conjugate of $n$.
We write $G \simeq H$ if $G$ and $H$ have identical literal forms, and $\le_{\mathbb{Z}}$ for the usual order of the integers, since integers as games are generally incomparable in mis\`ere play.
We write $\outL(G) = \mathscr{L}$ if Left wins going first on $G$ and $\outL(G) = \mathscr{R}$ otherwise, and symmetrically $\outR(G) = \mathscr{R}$ if Right wins going first on $G$ and $\outR(G) = \mathscr{L}$ otherwise.

The remedy for the lack of a computable comparison test and inverses in $\mathcal{M}$ is to compare games modulo a restricted set in the hope of regaining some structure.
\begin{definition}[Restricted Comparison]\label{def:MisereGE}
  \begin{align*}
    G & \ge_{\mathcal{A}} H \; \text{if and only if} \; \out(G + X) \ge \out(H + X) \; \text{for all games} \; X \in \mathcal{A} \\
    G & =_{\mathcal{A}} H \; \text{if and only if} \; \out(G + X) = \out(H + X) \; \text{for all games} \; X \in \mathcal{A}
  \end{align*}
\end{definition}
That is, in the restricted comparison $X$ ranges over the games in $\mathcal{A}$ rather than over all games in $\mathcal{M}$, as it would in the unrestricted comparison of normal play.
When $\mathcal{A}$ has certain closure properties it is called a universe.
Universes have been extensively studied~\cite{davies:InvertibilityMisereMultiverse:2024,larsson:AbsoluteCombinatorialGame:2025} and are well behaved under the restricted comparison.
\begin{definition}[{\cite[Definition 1.5 on p.~192]{siegel:GeneralDeadendingUniverse:2025}}]\label{def:universe}
  A non-empty set of games $\mathcal{U}$ is a \emph{universe} if it satisfies all of the following.
  \begin{enumerate}[label = (\alph*)]
    \item \emph{Additive Closure}: If $G, H \in \mathcal{U}$, then $G + H \in \mathcal{U}$,
    \item \emph{Conjugate Closure}: If $G \in \mathcal{U}$, then $\overline{G} \in \mathcal{U}$,
    \item \emph{Hereditary Closure}: If $G \in \mathcal{U}$, then $G^{\mathcal{L}}, G^{\mathcal{R}} \subseteq \mathcal{U}$,
    \item \emph{Dicotic Closure}: If $X, Y \subseteq \mathcal{U}$ are both non-empty and finite, then $\{X \mid Y\} \in \mathcal{U}$.
  \end{enumerate}
\end{definition}

The universes we work with restrict what can happen after a player runs out of moves in a component.
A \emph{Left end} is a game with no Left options, and a \emph{Right end} is a game with no Right options.
A Left end is \emph{dead} if all of its subpositions are Left ends; that is, once Left has no move in it, she never gets one there again, and dead Right ends are defined symmetrically.
A game is \emph{dead-ending} if every subposition that is an end is dead, and the dead-ending games form the universe $\mathcal{E}$~\cite[Definition 3 on p.~249]{larsson:ReversibilityCanonicalForm:2025}.

Blocked ends relax this condition: a Left end $X$ is \emph{blocked} if for every $X^R$ either $X^R$ is a blocked Left end or there exists some $X^{RL}$ that is a blocked Left end, and blocked Right ends are defined symmetrically.
In other words, Left can answer every Right move in a blocked Left end by returning to a blocked Left end.
A game is \emph{blocking} if every subposition that is an end is blocked, and the blocking games form the universe $\mathcal{B}$~\cite[Definition 4.2 on p.~12]{davies:PocancellationTheoremsCombinatorial:2026}.

A universe is \emph{dead-ending} or \emph{blocking} if all of its games are.
Every dead end is blocked, so $\mathcal{E} \subseteq \mathcal{B}$, and the inclusion is strict, as $\{\overline{1} \mid\}$ is blocking but not dead-ending.
Likewise, $\{\mid 2\}$ is not blocking, since it is a Left end whose Right option $2$ is not a Left end, and the only Left option $1$ of $2$ is not a Left end either.

Modulo a universe, the order of two games $G$ and $H$ is decided by a two-part recursive test on their options.

\begin{definition}[{\cite[Definition 2.3 on p.~195]{siegel:GeneralDeadendingUniverse:2025}}]\label{def:Strong}
  Let $G \in \mathcal{M}$ and $\mathcal{A} \subseteq \mathcal{M}$ be a set of games.
  \begin{itemize}
    \item $G$ is \emph{Left $\mathcal{A}$-strong} if $\outL(G + X) = \mathscr{L}$ for every Left end $X \in \mathcal{A}$.
    \item $G$ is \emph{Right $\mathcal{A}$-strong} if $\outR(G + X) = \mathscr{R}$ for every Right end $X \in \mathcal{A}$.
  \end{itemize}
\end{definition}

\begin{definition}[{\cite[Theorem 4 on p.~103]{larsson:AbsoluteCombinatorialGame:2025}}]\label{def:Proviso}
  Let $G, H \in \mathcal{M}$ and $\mathcal{A}$ be a set of games.
  An ordered pair $(G, H)$ satisfies
  \begin{itemize}
    \item the \emph{Left $\mathcal{A}$-proviso} if, when $H$ is a Left end, $G$ is Left $\mathcal{A}$-strong.
    \item the \emph{Right $\mathcal{A}$-proviso} if, when $G$ is a Right end, $H$ is Right $\mathcal{A}$-strong.
  \end{itemize}
  We say that $(G, H)$ satisfies the $\mathcal{A}$-proviso if it satisfies the Left and Right $\mathcal{A}$-provisos.
\end{definition}

We follow Siegel~\cite{siegel:GeneralDeadendingUniverse:2025} and Davies and Yadav~\cite{davies:InvertibilityMisereMultiverse:2024} in phrasing the proviso in terms of strong games.

\begin{definition}[{\cite[Theorem 4 on p.~103]{larsson:AbsoluteCombinatorialGame:2025}}]\label{def:Maintenance}
  Let $G, H \in \mathcal{M}$ and $\mathcal{A}$ be a set of games.
  An ordered pair $(G, H)$ satisfies
  \begin{itemize}
    \item \emph{Left $\mathcal{A}$-maintenance} if for every $H^L$ either there exists some $G^L$ with $G^L \ge_{\mathcal{A}} H^L$ or there exists some $H^{LR}$ with $G \ge_{\mathcal{A}} H^{LR}$.
    \item \emph{Right $\mathcal{A}$-maintenance} if for every $G^R$ either there exists some $H^R$ with $G^R \ge_{\mathcal{A}} H^R$ or there exists some $G^{RL}$ with $G^{RL} \ge_{\mathcal{A}} H$.
  \end{itemize}
  We say that $(G, H)$ satisfies $\mathcal{A}$-maintenance if it satisfies Left and Right $\mathcal{A}$-maintenance.
\end{definition}

For brevity, we give the pairs satisfying both conditions a name.

\begin{definition}[Promain Pair]\label{def:promain}
  An ordered pair of games $(G, H)$ is $\mathcal{A}$-\emph{promain} if it satisfies the $\mathcal{A}$-proviso and $\mathcal{A}$-maintenance.
\end{definition}

\begin{theorem}[Absolute Fundamental Theorem, {\cite[Theorem 4 on p.~103]{larsson:AbsoluteCombinatorialGame:2025}}, {\cite[Theorem 5.5 on p.~213]{siegel:GeneralDeadendingUniverse:2025}}]\label{thm:absolute-fundamental-thm}
  If $\mathcal{U}$ is a universe and $G, H \in \mathcal{M}$, then $G \ge_{\mathcal{U}} H$ if and only if the ordered pair $(G, H)$ is $\mathcal{U}$-promain.
\end{theorem}

The maintenance condition alone characterises the order in normal play, and the proviso is an additional condition on ends.
Parts of the~\nameref{thm:absolute-fundamental-thm} hold for more general sets than universes.
The proviso is necessary modulo any set of games, and promain pairs are ordered modulo any set with hereditary closure alone, which we call a \emph{hereditary} set.

\begin{lemma}[{\cite[Proposition 5 on p.~5]{davies:InvertibilityMisereMultiverse:2024}}]\label{thm:proviso_left_of_misereGE}
  If $G \ge_{\mathcal{A}} H$, then $(G, H)$ satisfies the $\mathcal{A}$-proviso.
\end{lemma}

\begin{lemma}[{\cite[Proposition 6 on p.~5]{davies:InvertibilityMisereMultiverse:2024}}]\label{thm:misereGE_of_maintenance_proviso}
  If $\mathcal{A}$ is a hereditary set and $(G, H)$ is $\mathcal{A}$-promain, then $G \ge_{\mathcal{A}} H$.
\end{lemma}

A game is \emph{$\mathscr{P}$-free} if none of its subpositions has outcome $\mathscr{P}$~\cite[Definition 2.2 on p.~5]{davies:SumsPFreeForms:2025}, and we write $\pf(\mathcal{A})$ for the set of $\mathscr{P}$-free games in $\mathcal{A}$.
In the literature, $\mathscr{P}$-free sometimes also refers to games equal to such a form; in this paper it always refers to the literal form.
If $\mathcal{A}$ is hereditary, then $\pf(\mathcal{A})$ is hereditary as well, and if $\mathcal{A}$ is closed under conjugation, then $\pf(\mathcal{A})$ is also closed under conjugation.
Although no non-zero game is invertible in $\mathcal{M}$, working modulo a universe may yield inverses: in $\mathcal{E}$ and in $\mathcal{B}$ the invertible games are, up to equality, exactly the $\mathscr{P}$-free games~\cite{davies:OrderInversesMonoid:2026,milley:InvertibleElementsMonoid:2022}, and $\mathscr{P}$-free blocking games are closed under addition~\cite[Theorem 4.9 on p.~27]{davies:SumsPFreeForms:2025}.
For a blocking universe $\mathcal{U}$, the set of $\mathscr{P}$-free forms modulo $\mathcal{U}$ forms a subgroup of the group of invertible elements of $\mathcal{U}/\!{=_{\mathcal{U}}}$: the forms are closed under addition and conjugation, and the conjugate is an inverse modulo $\mathcal{B}$ and thus modulo $\mathcal{U}$.
Working modulo $\pf(\mathcal{U})$ gives a further quotient, $\pf(\mathcal{U})/\!{=_{\pf(\mathcal{U})}}$, which is the group we study.
Its partial order is induced by $\ge_{\pf(\mathcal{U})}$ and is compatible with addition: if $G \ge_{\pf(\mathcal{U})} H$ and $K \in \pf(\mathcal{U})$, then $G + K \ge_{\pf(\mathcal{U})} H + K$, since $K + X \in \pf(\mathcal{U})$ for every $X \in \pf(\mathcal{U})$.
A sum of an integer and a $\mathscr{P}$-free form is still $\mathscr{P}$-free~\cite[Lemma 3.3 on p.~9]{davies:SumsPFreeForms:2025}; in particular, integers themselves are $\mathscr{P}$-free, and they are the main tool of this paper.

In normal play, a sum of two games with outcome $\mathscr{L}$ has outcome $\mathscr{L}$, and Left wins going first on a sum of a game with outcome $\mathscr{L}$ and a game with outcome $\mathscr{N}$.
This fails in mis\`ere play, even for $\mathscr{P}$-free games, but certain sets of games restore these properties for $\mathscr{P}$-free games.

\begin{definition}[{\cite[Definition 3.4 on p.~9]{davies:SumsPFreeForms:2025}; cf.~\cite[Theorem 4 on p.~4]{milley:InvertibleElementsMonoid:2022}}]\label{def:outcome-stable}
  A set of games $\mathcal{A}$ is \emph{outcome-stable} if for all $G, H \in \pf(\mathcal{A})$:
  \begin{enumerate}[label = (\alph*)]
    \item if $\out(G) = \out(H) = \mathscr{L}$, then $\out(G + H) = \mathscr{L}$,
    \item if $\out(G) = \out(H) = \mathscr{R}$, then $\out(G + H) = \mathscr{R}$,
    \item if $\out(G) = \mathscr{L}$ and $\out(H) = \mathscr{N}$, then $\outL(G + H) = \mathscr{L}$,
    \item if $\out(G) = \mathscr{R}$ and $\out(H) = \mathscr{N}$, then $\outR(G + H) = \mathscr{R}$.
  \end{enumerate}
\end{definition}

Outcome stability lets us compare $\mathscr{P}$-free games with $0$ using only their outcomes.
Our other tool is integers, which we add to games to shift their outcomes, so we need integers in our sets and need them to cancel.
A set of games $\mathcal{A}$ \emph{contains integers} if $n, \overline{n} \in \mathcal{A}$ for every $n \in \mathbb{N}$, where $\mathbb{N} = \{0, 1, 2, \ldots\}$ is the set of non-negative integers, and is \emph{closed under integer addition} if $G + n \in \mathcal{A}$ whenever $G \in \mathcal{A}$ and $n \in \mathbb{Z}$.

\begin{definition}[{\cite[Definition 3.12 on p.~15]{davies:SumsPFreeForms:2025}}]\label{def:integer-invertible}
  A set of games $\mathcal{A}$ is \emph{integer-invertible} if it contains integers and $n + \overline{n} =_{\mathcal{A}} 0$ for every $n \in \mathbb{N}$.
\end{definition}

A universe containing $1$ contains integers and is closed under integer addition, since the sum of the forms $n$ and $m$ is the form $n + m$ whenever $n$ and $m$ are both non-negative or both non-positive.
Every blocking universe containing integers is outcome-stable, since $\mathcal{B}$ is~\cite[Lemma 4.2 on p.~25]{davies:SumsPFreeForms:2025}, and integer-invertible, since $\mathcal{B}$ is~\cite[Lemma 4.5 on p.~26]{davies:SumsPFreeForms:2025}; both properties pass to subsets of $\mathcal{B}$ containing integers.
Hence all our results stated for outcome-stable or integer-invertible universes containing integers hold for blocking universes containing integers.

The tipping points measure how far a game is from changing its outcome when integers are added.

\begin{definition}[Tipping points, {\cite[Definition 5 on p.~6]{milley:InvertibleElementsMonoid:2022}}]\label{def:tipping-points}
  For a game $G$, the \emph{$\mathscr{R}$-tipping point} $\rtip(G)$ is the least non-negative integer $m$ such that $\out(G + m) = \mathscr{R}$, and the \emph{$\mathscr{L}$-tipping point} $\ltip(G)$ is the least non-negative integer $m$ such that $\out(G + \overline{m}) = \mathscr{L}$.
  The \emph{$\mathscr{N}$-tipping point} $\ntip(G)$ is the least non-negative integer $m$ such that $\out(G + m) = \mathscr{N}$ or $\out(G + \overline{m}) = \mathscr{N}$.
  The tipping points exist for every game~\cite[Theorem 3.2 on p.~8]{davies:SumsPFreeForms:2025}.
\end{definition}

In~\cref{sec:order} we give a recursive comparison test for $\ge_{\pf(\mathcal{U})}$ when $\mathcal{U}$ is a blocking universe containing integers.
In~\cref{sec:canonical} we use it to show that every game has a unique smallest representative modulo $\pf(\mathcal{U})$, obtained by a reduction procedure, and that this canonical form does not depend on $\mathcal{U}$.
Every result in this paper has been formalised and verified in Lean~4; see~\cref{ax:lean} for the list of theorems.

\section{Order in the Invertible Subgroups}\label{sec:order}

Let $\mathcal{U}$ be a blocking universe containing integers.
The set $\pf(\mathcal{U})$ is hereditary, so promain pairs are ordered by~\cref{thm:misereGE_of_maintenance_proviso}, and the proviso is necessary by~\cref{thm:proviso_left_of_misereGE}; it remains to deal with maintenance.
Maintenance depends on the forms of the games, not only on their values modulo $\pf(\mathcal{U})$.
So if $G \ge_{\pf(\mathcal{U})} H$ but $(G, H)$ fails maintenance, we look for games $G' =_{\pf(\mathcal{U})} G$ and $H' =_{\pf(\mathcal{U})} H$ for which maintenance is necessary, and test $(G', H')$ instead.

\subsection{Downlinking}

\begin{definition}[{\cite[Definition 5.9 on p.~214]{siegel:GeneralDeadendingUniverse:2025}}]\label{def:downlinked}
  A game $G$ is $\mathcal{A}$-\emph{downlinked} to $H$ if there exists some $X \in \mathcal{A}$ such that $\outL(G + X) = \mathscr{R}$ and $\outR(H + X) = \mathscr{L}$; we then say that $G$ is downlinked to $H$ \emph{through} $X$ and call $X$ a \emph{downlinking witness}.
\end{definition}

In the absolute comparison test, maintenance is shown to be necessary using downlinking.
Downlinking is useful because comparability rules it out between a game and the options of the other game.

\begin{lemma}[{\cite[proof of Theorem 5.5 on p.~215]{siegel:GeneralDeadendingUniverse:2025}}]\label{thm:not_downlinked_left_option_of_misereGE}
  If $\mathcal{A}$ is a set of games and $G \ge_{\mathcal{A}} H$, then
  \begin{enumerate}[label = (\roman*)]
    \item $G$ is not $\mathcal{A}$-downlinked to any $H^L$, and
    \item no $G^R$ is $\mathcal{A}$-downlinked to $H$.
  \end{enumerate}
\end{lemma}

\begin{lemma}[{\cite[Lemma 5.10 on p.~214]{siegel:GeneralDeadendingUniverse:2025}}]\label{thm:downlinked_iff_universe}
  If $\mathcal{U}$ is a universe and $G, H \in \mathcal{M}$, then $G$ is $\mathcal{U}$-downlinked to $H$ if and only if $G^L \not\ge_{\mathcal{U}} H$ for all $G^L$ and $G \not\ge_{\mathcal{U}} H^R$ for all $H^R$.
\end{lemma}

Modulo a universe, downlinking is thus characterised by the options of the two games.
Together with~\cref{thm:not_downlinked_left_option_of_misereGE}, this is how the necessity of maintenance is proved for universes.
We would like to use the same argument modulo $\pf(\mathcal{U})$, so we need the ``if'' direction of~\cref{thm:downlinked_iff_universe} with a downlinking witness in $\pf(\mathcal{U})$.
Siegel's construction of the witness cannot be used for this, because the witness it produces is not always $\mathscr{P}$-free; instead, we build the witness from integers, using tipping points.

\begin{lemma}\label{thm:separating_pair_of_right_iff_left}
  If $\mathcal{U}$ is a universe containing integers, $G, H \in \pf(\mathcal{U})$, and $G \not\ge_{\pf(\mathcal{U})} H$, then both of the following hold:
  \begin{enumerate}[label = (\roman*)]
    \item\label{itm:separation:i} there exists some $X \in \pf(\mathcal{U})$ such that $\outL(G + X) = \mathscr{R}$ and $\outL(H + X) = \mathscr{L}$, and
    \item\label{itm:separation:ii} there exists some $Y \in \pf(\mathcal{U})$ such that $\outR(G + Y) = \mathscr{R}$ and $\outR(H + Y) = \mathscr{L}$.
  \end{enumerate}
\end{lemma}
\begin{proof}
  At least one of~\ref{itm:separation:i} and~\ref{itm:separation:ii} holds by the definition of $\ge_{\pf(\mathcal{U})}$, and by symmetry we may assume that~\ref{itm:separation:i} holds for some $X \in \pf(\mathcal{U})$.
  We will show that~\ref{itm:separation:ii} holds as well.
  Let $H^{R_1}, \ldots, H^{R_k}$ be the Right options of $H$, and let
  \[
    Y \simeq \left\{ \overline{1}, \overline{\ltip(H^{R_1})}, \ldots, \overline{\ltip(H^{R_k})} \mid X \right\}
  \]
  where $\ltip(H^{R_i})$ is the $\mathscr{L}$-tipping point of each $H^{R_i}$.
  By dicotic closure, $Y \in \mathcal{U}$.
  Its options are $\mathscr{P}$-free, and Left wins going first on $Y$ by moving to $\overline{1}$, so $Y \in \pf(\mathcal{U})$.

  Right wins going first on $G + Y$ by moving to $G + X$, since $\outL(G + X) = \mathscr{R}$, so $\outR(G + Y) = \mathscr{R}$.
  Since $X$ is a Right option of $Y$, the game $H + Y$ is not a Right end, so it remains to show that Left wins after every Right move on $H + Y$.
  If Right moves to $H + X$, then Left wins since $\outL(H + X) = \mathscr{L}$.
  If Right moves to some $H^{R_i} + Y$, then Left answers with $H^{R_i} + \overline{\ltip(H^{R_i})}$, which has outcome $\mathscr{L}$ by the definition of the $\mathscr{L}$-tipping point, so Right loses going first there.
\end{proof}

The analogue of~\cref{thm:separating_pair_of_right_iff_left} modulo a universe $\mathcal{U}$, with $X, Y \in \mathcal{U}$, is due to Siegel~\cite[Lemma 5.8 on p.~214]{siegel:GeneralDeadendingUniverse:2025}, whose witness for~\ref{itm:separation:ii} has the same shape but uses Left options that are not always $\mathscr{P}$-free.

Next, we compare $\mathscr{P}$-free games with outcome $\mathscr{L}$ to $0$.
We use these results to show that the downlinking witness in~\cref{thm:downlinked_of_not_isEnd_left} is $\mathscr{P}$-free.

\begin{lemma}\label{thm:misereGE_zero_of_misereOutcome_L}
  If $\mathcal{A}$ is outcome-stable and $G \in \pf(\mathcal{A})$ with $\out(G) = \mathscr{L}$, then $G \ge_{\pf(\mathcal{A})} 0$.
  Symmetrically, if $\out(G) = \mathscr{R}$, then $0 \ge_{\pf(\mathcal{A})} G$.
\end{lemma}
\begin{proof}
  Suppose that $\out(G) = \mathscr{L}$; the other case is symmetric.
  Let $X \in \pf(\mathcal{A})$; we show that $\out(G + X) \ge \out(X)$.
  If $\out(X) = \mathscr{L}$, then $\out(G + X) = \mathscr{L}$ by outcome stability.
  If $\out(X) = \mathscr{N}$, then Left wins going first on $G + X$ by outcome stability, so $\out(G + X) \in \{\mathscr{L}, \mathscr{N}\}$.
  If $\out(X) = \mathscr{R}$, there is nothing to show.
\end{proof}

\begin{lemma}\label{thm:exists_leftMove_misereGE_zero_of_misereOutcome_add_neg_one_L}
  If $\mathcal{A}$ is an outcome-stable, hereditary set, $G \in \pf(\mathcal{A})$ is not a Left end, and $\out(G + \overline{1}) = \mathscr{L}$, then there exists some $G^L$ such that $G^L \ge_{\pf(\mathcal{A})} 0$.
\end{lemma}
\begin{proof}
  Since Right does not win going first on $G + \overline{1}$, Right's move to $G + 0 \simeq G$ loses, so Left wins going first on $G$.
  As $G$ is not a Left end, there must exist some $G^L$ such that Right does not win going first on $G^L$.
  As $\mathcal{A}$ is hereditary, $G^L \in \pf(\mathcal{A})$, and since $G^L$ is $\mathscr{P}$-free, $\out(G^L) = \mathscr{L}$.
  Hence $G^L \ge_{\pf(\mathcal{A})} 0$ by~\cref{thm:misereGE_zero_of_misereOutcome_L}.
\end{proof}

\begin{lemma}\label{thm:downlinked_of_not_isEnd_left}
  If $\mathcal{U}$ is an outcome-stable universe containing integers, $G, H \in \pf(\mathcal{U})$, $G^L \not\ge_{\pf(\mathcal{U})} H$ for all $G^L$, and $G \not\ge_{\pf(\mathcal{U})} H^R$ for all $H^R$, and either $G$ is not a Left end or $H$ is not a Right end, then $G$ is $\pf(\mathcal{U})$-downlinked to $H$.
\end{lemma}
\begin{proof}
  Suppose $G$ is not a Left end.
  Let
  \begin{align*}
    \mathcal{X} & = \left\{ X_i \mid \outL(G^{L_i} + X_i) = \mathscr{R} \; \text{and} \; \outL(H + X_i) = \mathscr{L} \right\}  \\
    \mathcal{Y} & = \left\{ Y_i \mid \outR(G + Y_i) = \mathscr{R} \; \text{and} \; \outR(H^{R_i} + Y_i) = \mathscr{L} \right\}.
  \end{align*}
  Since $G^L \not\ge_{\pf(\mathcal{U})} H$ for all $G^L$ and $G \not\ge_{\pf(\mathcal{U})} H^R$ for all $H^R$, such $X_i$ and $Y_i$ exist by~\cref{thm:separating_pair_of_right_iff_left}.
  Moreover, $\mathcal{X}$ is non-empty since $G$ is not a Left end.
  Set
  \[
    T \simeq
    \begin{cases}
      \{ \rtip(G) \mid \mathcal{X}\}                  & \text{if} \; \out(G + \overline{1}) = \mathscr{L} \; \text{and} \; H \; \text{is a Right end,}     \\
      \{ \mathcal{Y} \mid \mathcal{X} \}              & \text{if} \; \out(G + \overline{1}) = \mathscr{L} \; \text{and} \; H \; \text{is not a Right end,} \\
      \{\overline{1}, \mathcal{Y} \mid \mathcal{X} \} & \text{otherwise}
    \end{cases}
  \]
  where $\rtip(G)$ is the $\mathscr{R}$-tipping point of $G$.
  We will show that $G$ is $\pf(\mathcal{U})$-downlinked to $H$ through $T$.

  First, $T \in \mathcal{U}$ by dicotic closure; so to show that $T \in \pf(\mathcal{U})$, it suffices to show that $\out(T) \ne \mathscr{P}$.
  If $\out(G + \overline{1}) = \mathscr{L}$, then there is some $G^{L_k}$ with $G^{L_k} \ge_{\pf(\mathcal{U})} 0$ by~\cref{thm:exists_leftMove_misereGE_zero_of_misereOutcome_add_neg_one_L}, and Right wins going first on $T$ by moving to $X_k$.
  Indeed, if Left won going first on $X_k$, then Left would also win going first on $G^{L_k} + X_k$, since $G^{L_k} \ge_{\pf(\mathcal{U})} 0$, contradicting the choice of $X_k$.
  Otherwise, $\out(G + \overline{1}) \ne \mathscr{L}$, and Left wins going first on $T$ by moving to $\overline{1}$.

  Next, we show that Left does not win going first on $G + T$.
  Since $G$ is not a Left end, neither is $G + T$, so Left has to move.
  If Left moves to some $G^{L_k} + T$, then Right answers with $G^{L_k} + X_k$, on which Left going first loses by the choice of $X_k$.
  If Left moves to some $G + Y_k$, then Right wins going first from there by the choice of $Y_k$.
  If Left moves to $G + \rtip(G)$, then Right wins going first from there by definition of the $\mathscr{R}$-tipping point.
  Otherwise, Left moves to $G + \overline{1}$, which is only possible when $\out(G + \overline{1}) \ne \mathscr{L}$.
  Since $G + \overline{1}$ is $\mathscr{P}$-free, we get $\out(G + \overline{1}) \in \{\mathscr{N}, \mathscr{R}\}$, so Right wins going first on $G + \overline{1}$.

  Finally, we show that Right does not win going first on $H + T$.
  Since $T$ has the Right options $X_i$, the game $H + T$ is not a Right end, so Right has to move.
  A Right move to $H + X_k$ loses by the choice of $X_k$, and a Right move to $H^{R_k} + T$ is answered by $H^{R_k} + Y_k$, on which Right going first loses by the choice of $Y_k$.

  If $H$ is not a Right end, then the mirror argument holds by taking $\overline{H}$ and $\overline{G}$.
\end{proof}

Thus~\cref{thm:downlinked_of_not_isEnd_left} gives the ``if'' direction of~\cref{thm:downlinked_iff_universe} modulo $\pf(\mathcal{U})$ rather than modulo $\mathcal{U}$, but only when $G$ is not a Left end or $H$ is not a Right end.
Under these assumptions, maintenance is necessary by the same argument as in the proof of the~\nameref{thm:absolute-fundamental-thm}.

\begin{theorem}\label{thm:misereGE_iff_promain_not_isEnd_left_right}
  If $\mathcal{U}$ is an outcome-stable integer-invertible universe, $G \in \pf(\mathcal{U})$ is not a Left end, and $H \in \pf(\mathcal{U})$ is not a Right end, then $G \ge_{\pf(\mathcal{U})} H$ if and only if $(G, H)$ is $\pf(\mathcal{U})$-promain.
\end{theorem}
\begin{proof}
  The ``$\Leftarrow$'' direction holds since $\pf(\mathcal{U})$ is hereditary (\cref{thm:misereGE_of_maintenance_proviso}).
  For ``$\Rightarrow$'', the proviso is necessary by~\cref{thm:proviso_left_of_misereGE}, so it only remains to show that $G \ge_{\pf(\mathcal{U})} H$ implies maintenance.
  Suppose that $G \ge_{\pf(\mathcal{U})} H$.

  For Left maintenance, pick any $H^L$ and suppose for the sake of contradiction that $G^L \not\ge_{\pf(\mathcal{U})} H^L$ for all $G^L$ and $G \not\ge_{\pf(\mathcal{U})} H^{LR}$ for all $H^{LR}$.
  Then $G$ is $\pf(\mathcal{U})$-downlinked to $H^L$ by~\cref{thm:downlinked_of_not_isEnd_left}, contradicting~\cref{thm:not_downlinked_left_option_of_misereGE} since $G \ge_{\pf(\mathcal{U})} H$.

  Similarly, for Right maintenance, pick any $G^R$ and suppose for the sake of contradiction that $G^R \not\ge_{\pf(\mathcal{U})} H^R$ for all $H^R$ and $G^{RL} \not\ge_{\pf(\mathcal{U})} H$ for all $G^{RL}$.
  Then $G^R$ is $\pf(\mathcal{U})$-downlinked to $H$ by~\cref{thm:downlinked_of_not_isEnd_left}, contradicting~\cref{thm:not_downlinked_left_option_of_misereGE} since $G \ge_{\pf(\mathcal{U})} H$.
\end{proof}

Now we will show how to work around these non-end assumptions in blocking universes, so that the results give a comparison test modulo $\pf(\mathcal{U})$ for arbitrary games in $\pf(\mathcal{U})$.
The core observation is that downlinking is preserved by equality modulo $\pf(\mathcal{U})$ but maintenance is not; thus, we can replace games in the comparison test.

\subsection{Blocking Ends}

In this subsection, we will explore properties of blocked ends with the end goal of being able to work around the extra hypothesis in \cref{thm:misereGE_iff_promain_not_isEnd_left_right}.
Davies, Miller, and Milley established a few results about outcomes of blocking ends under addition~\cite{davies:SumsPFreeForms:2025}.
We will start by expanding them for the next-win case.

\begin{lemma}[{\cite[Lemma 4.1 on p.~24]{davies:SumsPFreeForms:2025}}]\label{thm:misereOutcome_ofPlayer_add_isEnd}
  If $G, H \in \pf(\mathcal{B})$ with $\out(G) = \mathscr{L}$ and $H$ is a Left end, then $\out(G + H) = \mathscr{L}$.
\end{lemma}

Observe that the mirror holds as well, so if $G, H \in \pf(\mathcal{B})$ with $\out(G) = \mathscr{R}$ and $H$ is a Right end, then $\out(G + H) = \mathscr{R}$.

\begin{lemma}\label{thm:misereOutcome_N_isEnd_NN}
  If $G, H \in \pf(\mathcal{B})$ with $\out(G) = \out(H) = \mathscr{N}$, and at least one of them is an end, then $\out(G + H) = \mathscr{N}$.
\end{lemma}
\begin{proof}
  We may assume that $G$ is an end.
  We show that Right wins going first on $G + H$, by induction on $H$.
  Left wins going first on $G + H$ by the same argument applied to $\overline{G}$ and $\overline{H}$, since $\overline{G}$ is again an end.

  \begin{itemize}
    \item If $G \simeq 0$, then $\outR(G + H) = \outR(H) = \mathscr{R}$.
    \item If $G$ is a non-zero Left end, then there is some $G^R$ such that $\out(G^R) = \mathscr{R}$.
          \begin{itemize}
            \item If $H$ is a Right end, then Right wins going first on $G + H$ by moving to $G^R + H$, since $\out(G^R + H) = \mathscr{R}$ by the mirror of~\cref{thm:misereOutcome_ofPlayer_add_isEnd}.
            \item If $H$ is not a Right end, then there is some $H^R$ such that $\out(H^R) = \mathscr{R}$ and therefore $H^R$ is not a Left end.
                  Right moves to $G + H^R$, and we show that Left does not win going first from there.
                  As $H^R$ is not a Left end, neither is $G + H^R$, so Left has to move, and since $G$ is a Left end, every Left move is to some $G + H^{RL}$.
                  Right wins going first on $H^{RL}$ because $\out(H^R) = \mathscr{R}$, so $\out(H^{RL}) \in \{\mathscr{N}, \mathscr{R}\}$.
                  If $\out(H^{RL}) = \mathscr{N}$, then $\outR(G + H^{RL}) = \mathscr{R}$ by induction, and if $\out(H^{RL}) = \mathscr{R}$, then $\outR(G + H^{RL}) = \mathscr{R}$ by outcome stability.
          \end{itemize}
    \item If $G$ is a non-zero Right end:
          \begin{itemize}
            \item If $H$ is a Right end, then so is $G + H$, and Right wins going first.
            \item If $H$ is not a Right end, then there is some $H^R$ such that $\out(H^R) = \mathscr{R}$ and therefore $H^R$ is not a Left end.
                  Right moves to $G + H^R$, and we show that Left does not win going first from there.
                  As $H^R$ is not a Left end, neither is $G + H^R$, so Left has to move.
                  If Left moves to some $G + H^{RL}$, then Right wins going first on $H^{RL}$ because $\out(H^R) = \mathscr{R}$, so $\out(H^{RL}) \in \{\mathscr{N}, \mathscr{R}\}$.
                  In the first case $\outR(G + H^{RL}) = \mathscr{R}$ by induction, and in the second case by outcome stability.
                  If Left moves to some $G^L + H^R$, we use that $G$ is a blocked Right end.
                  Either $G^L$ is a blocked Right end, and then $\out(G^L + H^R) = \mathscr{R}$ by the mirror of~\cref{thm:misereOutcome_ofPlayer_add_isEnd}, so Right wins going first; or some $G^{LR}$ is a blocked Right end, and then Right moves to $G^{LR} + H^R$, where Left going first loses for the same reason.\qedhere
          \end{itemize}
  \end{itemize}
\end{proof}

Checking if a game is $\mathcal{B}$-strong can be done by a recursive test~\cite[Theorem 3.1 on p.~7]{davies:OrderInversesMonoid:2026}, and for $\mathscr{P}$-free games in blocking universes, the proviso can be checked locally by computing outcomes.
The following lemma is a generalisation of~\cite[Lemma 4.4 on p.~25]{davies:SumsPFreeForms:2025} from $\mathcal{B}$ to an arbitrary set of blocking games with zero, and it will allow us to show equality modulo $\pf(\mathcal{U})$ for an arbitrary blocking universe $\mathcal{U}$ containing integers.

\begin{lemma}\label{PFreeBlocking.strong_iff_winsGoingFirst}
  If $\mathcal{A}$ is a set of blocking games with $0 \in \mathcal{A}$ and $G \in \mathcal{M}$ is $\mathscr{P}$-free, then $G$ is Left $\mathcal{A}$-strong if and only if $\outL(G) = \mathscr{L}$.
  Symmetrically, $G$ is Right $\mathcal{A}$-strong if and only if $\outR(G) = \mathscr{R}$.
\end{lemma}
\begin{proof}
  We prove the statement for Left; the statement for Right is symmetric.
  If $G$ is Left $\mathcal{A}$-strong, then $\outL(G) = \outL(G + 0) = \mathscr{L}$, since $0 \in \mathcal{A}$ is a Left end.

  For the converse, every Left end in $\mathcal{A}$ is blocked, so it suffices to prove the following two claims for every $\mathscr{P}$-free game $G$ and every blocked Left end $X$.
  \begin{enumerate}[label = (\roman*)]
    \item\label{itm:strong:i} If $\outL(G) = \mathscr{L}$, then $\outL(G + X) = \mathscr{L}$.
    \item\label{itm:strong:ii} If $\outR(G) = \mathscr{L}$, then $\outR(G + X) = \mathscr{L}$.
  \end{enumerate}
  Note that~\ref{itm:strong:i} alone is sufficient for the overall result; however, we need both clauses in the induction step, so we prove them simultaneously by induction on $G + X$.
  For~\ref{itm:strong:i}, if $G$ is a Left end, then so is $G + X$, and Left wins going first.
  Otherwise, since Left wins going first on $G$, there is some $G^L$ such that $\outR(G^L) = \mathscr{L}$.
  Left moves to $G^L + X$ and wins by~\ref{itm:strong:ii}.

  For~\ref{itm:strong:ii}, note that $G$ is not a Right end since $\outR(G) = \mathscr{L}$, so Right has to move in $G + X$.
  If Right moves to some $G^R + X$, then Left wins going first on $G^R$ because $\outR(G) = \mathscr{L}$, so Left wins going first on $G^R + X$ by~\ref{itm:strong:i}.
  If Right moves to some $G + X^R$, then, as $X$ is blocked, either $X^R$ is a blocked Left end, or there is some $X^{RL}$ that is a blocked Left end.
  In the first case, since $G$ is $\mathscr{P}$-free and Right does not win going first on $G$, we have $\outL(G) = \mathscr{L}$, so Left wins going first on $G + X^R$ by~\ref{itm:strong:i}.
  In the second case, Left moves to $G + X^{RL}$ and wins by~\ref{itm:strong:ii}.
\end{proof}

\begin{lemma}\label{thm:isEnd_right_zero_misereGE}
  If $\mathcal{U}$ is a blocking universe containing integers and $G \in \pf(\mathcal{U})$ is a Right end, then $0 \ge_{\pf(\mathcal{U})} G$.
  Symmetrically, if $G$ is a Left end, then $G \ge_{\pf(\mathcal{U})} 0$.
\end{lemma}
\begin{proof}
  Suppose that $G$ is a Right end, so $\out(G) \in \{\mathscr{N}, \mathscr{R}\}$.
  We show that $\out(X) \ge \out(G + X)$ for every $X \in \pf(\mathcal{U})$.
  If $\out(X) = \mathscr{L}$, the result is immediate.
  If $\out(X) = \mathscr{R}$, then $\out(G + X) = \mathscr{R}$ by the mirror of~\cref{thm:misereOutcome_ofPlayer_add_isEnd}.
  If $\out(X) = \mathscr{N}$ and $\out(G) = \mathscr{N}$, then $\out(G + X) = \mathscr{N}$ by~\cref{thm:misereOutcome_N_isEnd_NN}.
  If $\out(X) = \mathscr{N}$ and $\out(G) = \mathscr{R}$, then $\outR(G + X) = \mathscr{R}$ by outcome stability, so $\out(G + X) \le \mathscr{N}$.
  If $G$ is a Left end, then $G \ge_{\pf(\mathcal{U})} 0$ holds by symmetry.
\end{proof}

Now we have all prerequisites in place to show an equality that lets us replace a Right end with a non-Right end in the promain test, working around one of the restrictions of \cref{thm:downlinked_of_not_isEnd_left}.

\begin{lemma}\label{thm:reduction_plug_end_not_isEnd_left}
  If $\mathcal{U}$ is a blocking universe containing integers and $G \in \pf(\mathcal{U})$ is a non-zero Right end, then $\{G^{\mathcal{L}} \mid 1\} \in \pf(\mathcal{U})$ and $G =_{\pf(\mathcal{U})} \{G^{\mathcal{L}} \mid 1\}$.
  Symmetrically, if $G$ is a non-zero Left end, then $\{\overline{1} \mid G^{\mathcal{R}}\} \in \pf(\mathcal{U})$ and $G =_{\pf(\mathcal{U})} \{\overline{1} \mid G^{\mathcal{R}}\}$.
\end{lemma}
\begin{proof}
  Suppose $G$ is a non-zero Right end and set $H \simeq \{G^{\mathcal{L}} \mid 1\}$.
  Since $G$ is a non-zero Right end it has Left options, so $H \in \mathcal{U}$ by dicotic closure.
  Also Right wins going first on $H$ by moving to $1$, so $H \in \pf(\mathcal{U})$.
  We will prove $G \ge_{\pf(\mathcal{U})} H$ and $H \ge_{\pf(\mathcal{U})} G$ by showing that maintenance and proviso hold (\cref{thm:misereGE_of_maintenance_proviso}).
  In both directions Left maintenance holds because $G$ and $H$ have the same Left options, and the Left proviso is vacuous because neither game is a Left end.

  For $G \ge_{\pf(\mathcal{U})} H$, Right maintenance is vacuous since $G$ has no Right options.
  As $G$ is a Right end, the proviso requires $H$ to be Right $\pf(\mathcal{U})$-strong, which holds by~\cref{PFreeBlocking.strong_iff_winsGoingFirst} because Right wins going first on $H$.

  For $H \ge_{\pf(\mathcal{U})} G$, Right maintenance concerns the only Right option $1$ of $H$, whose Left option $0$ satisfies $0 \ge_{\pf(\mathcal{U})} G$ by~\cref{thm:isEnd_right_zero_misereGE}, and the proviso holds since $H$ is not a Right end.
\end{proof}

\Cref{thm:misereGE_iff_promain_not_isEnd_left_right} requires $H$ not to be a Right end.
With the help of \cref{thm:reduction_plug_end_not_isEnd_left}, we can transport the result to the case where it is a non-zero Right end.

\begin{lemma}\label{thm:misereGE_iff_promain_not_isEnd_left_left}
  If $\mathcal{U}$ is a blocking universe containing integers, $G \in \pf(\mathcal{U})$ is not a Left end, and $H \in \pf(\mathcal{U})$ is a non-zero Right end, then $G \ge_{\pf(\mathcal{U})} H$ if and only if $(G, \{H^{\mathcal{L}} \mid 1\})$ is $\pf(\mathcal{U})$-promain.
  Symmetrically, if $G \in \pf(\mathcal{U})$ is a non-zero Left end and $H \in \pf(\mathcal{U})$ is not a Right end, then $G \ge_{\pf(\mathcal{U})} H$ if and only if $(\{\overline{1} \mid G^{\mathcal{R}}\}, H)$ is $\pf(\mathcal{U})$-promain.
\end{lemma}
\begin{proof}
  By~\cref{thm:reduction_plug_end_not_isEnd_left}, $H =_{\pf(\mathcal{U})} \{H^{\mathcal{L}} \mid 1\} \in \pf(\mathcal{U})$, and the latter is not a Right end, so the claim is~\cref{thm:misereGE_iff_promain_not_isEnd_left_right} applied to $G$ and $\{H^{\mathcal{L}} \mid 1\}$.
  The symmetric claim follows in the same way from $G =_{\pf(\mathcal{U})} \{\overline{1} \mid G^{\mathcal{R}}\} \in \pf(\mathcal{U})$, as $\{\overline{1} \mid G^{\mathcal{R}}\}$ is not a Left end.
\end{proof}

If $G$ is a Left end and $H$ is a Right end, then $G \ge_{\pf(\mathcal{U})} 0 \ge_{\pf(\mathcal{U})} H$ by~\cref{thm:isEnd_right_zero_misereGE}.
So it remains to handle the case when $G \simeq 0$ and, symmetrically, $H \simeq 0$, where the only non-trivial case is $\out(H) = \mathscr{N}$.
For that, we will develop a new equality just like we did in \cref{thm:reduction_plug_end_not_isEnd_left}.

\begin{definition}\label{def:dropRightEnds}
  For a game $G$, let $G_{\notRightEnd}$ be the game obtained from $G$ by deleting the Left options that are Right ends, and let $G_{\notLeftEnd}$ be the game obtained from $G$ by deleting the Right options that are Left ends.
\end{definition}

\begin{lemma}\label{thm:misereEQ_dominated_not_isEnd_right}
  If $\mathcal{U}$ is a blocking universe containing integers, $G \in \pf(\mathcal{U})$, and $\outL(G) = \mathscr{L}$, then $G =_{\pf(\mathcal{U})} G_{\notRightEnd}$.
  Symmetrically, if $\outR(G) = \mathscr{R}$, then $G =_{\pf(\mathcal{U})} G_{\notLeftEnd}$.
\end{lemma}
\begin{proof}
  Suppose that $\outL(G) = \mathscr{L}$; the other case is symmetric.
  By domination, it suffices to show that every $G^L$ satisfies $G^L \le_{\pf(\mathcal{U})} G^{L'}$ for some $G^{L'}$ that is not a Right end.
  If $G^L$ is not a Right end, then take $G^{L'} \simeq G^L$.
  Otherwise, since Left wins going first on $G$ and $G$ is not a Left end, there is some $G^{L'}$ such that Right does not win going first on $G^{L'}$, so $G^{L'}$ is not a Right end and thus $\out(G^{L'}) = \mathscr{L}$.
  Then $G^{L'} \ge_{\pf(\mathcal{U})} 0$ by~\cref{thm:misereGE_zero_of_misereOutcome_L} and $0 \ge_{\pf(\mathcal{U})} G^L$ by~\cref{thm:isEnd_right_zero_misereGE}, so $G^{L'} \ge_{\pf(\mathcal{U})} G^L$.
\end{proof}

\begin{lemma}\label{thm:zero_misereGE_iff}
  If $\mathcal{U}$ is a blocking universe containing integers and $H \in \pf(\mathcal{U})$, then $0 \ge_{\pf(\mathcal{U})} H$ if and only if either $\out(H) = \mathscr{R}$, or $\out(H) = \mathscr{N}$ and $(0, H_{\notRightEnd})$ is $\pf(\mathcal{U})$-promain.
  Symmetrically, $G \ge_{\pf(\mathcal{U})} 0$ if and only if either $\out(G) = \mathscr{L}$, or $\out(G) = \mathscr{N}$ and $(G_{\notLeftEnd}, 0)$ is $\pf(\mathcal{U})$-promain.
\end{lemma}
\begin{proof}
  We prove the statement for $0 \ge_{\pf(\mathcal{U})} H$; the other statement is symmetric.
  If $\out(H) = \mathscr{L}$, then $0 \not\ge_{\pf(\mathcal{U})} H$, and if $\out(H) = \mathscr{R}$, then $0 \ge_{\pf(\mathcal{U})} H$ by~\cref{thm:misereGE_zero_of_misereOutcome_L}.
  Otherwise, $\out(H) = \mathscr{N}$, so $\outL(H) = \mathscr{L}$.
  By~\cref{thm:misereEQ_dominated_not_isEnd_right} we have $H =_{\pf(\mathcal{U})} H_{\notRightEnd}$, so the ``$\Leftarrow$'' direction holds by~\cref{thm:misereGE_of_maintenance_proviso}.
  For ``$\Rightarrow$'', suppose $0 \ge_{\pf(\mathcal{U})} H$, so that $0 \ge_{\pf(\mathcal{U})} H_{\notRightEnd}$.
  The proviso holds by~\cref{thm:proviso_left_of_misereGE}, and Right maintenance holds vacuously as $0$ has no Right options.
  For Left maintenance, let $H^L$ be a Left option of $H_{\notRightEnd}$, and suppose for the sake of contradiction that $0 \not\ge_{\pf(\mathcal{U})} H^{LR}$ for all $H^{LR}$.
  Since $H^L$ is not a Right end, $0$ is $\pf(\mathcal{U})$-downlinked to $H^L$ by~\cref{thm:downlinked_of_not_isEnd_left}, contradicting~\cref{thm:not_downlinked_left_option_of_misereGE}.
\end{proof}

We close with some further consequences for blocking ends.
Although these results are not needed for the comparison test, they will be used later to construct canonical forms.
In particular, for a blocking universe $\mathcal{U}$ containing integers, every end in $\pf(\mathcal{U})$ is equal modulo $\pf(\mathcal{U})$ to an integer.

\begin{lemma}\label{misereGE_intCast_of_forall_rightMoves}
  If $\mathcal{U}$ is a blocking universe containing integers, $G \in \pf(\mathcal{U})$ is not a Right end, $\out(G) \ne \mathscr{R}$, $n \in \mathbb{Z}$, $n \le_{\mathbb{Z}} -1$, and every $G^R$ satisfies either $G^R \ge_{\pf(\mathcal{U})} n + 1$ or $G^{RL} \ge_{\pf(\mathcal{U})} n$ for some $G^{RL}$, then $G \ge_{\pf(\mathcal{U})} n$.
\end{lemma}
\begin{proof}
  The set $\pf(\mathcal{U})$ is hereditary, so we will show $G \ge_{\pf(\mathcal{U})} n$ by checking maintenance and the proviso for $(G, n)$ (\cref{thm:misereGE_of_maintenance_proviso}).
  Left maintenance is vacuous since $n$ is a Left end, and Right maintenance is exactly the hypothesis since the only Right option of $n$ is $n + 1$.
  The Right proviso is vacuous, and the Left proviso holds by~\cref{PFreeBlocking.strong_iff_winsGoingFirst} since $\out(G) \ne \mathscr{R}$, so Left wins going first on $G$.
\end{proof}

For example, let $G \simeq \{\overline{1} \mid \overline{1}\}$ and $n = -2$.
Then $G \in \pf(\mathcal{B})$, and its only Right option satisfies $\overline{1} \ge_{\pf(\mathcal{B})} n + 1$, so~\cref{misereGE_intCast_of_forall_rightMoves} gives $\{\overline{1} \mid \overline{1}\} \ge_{\pf(\mathcal{B})} \overline{2}$.

\begin{lemma}\label{misereGE_neg_one_of_misereOutcome_L}
  If $\mathcal{U}$ is a blocking universe containing integers, $G \in \pf(\mathcal{U})$, and $\out(G) = \mathscr{L}$, then $G \ge_{\pf(\mathcal{U})} \overline{1}$.
  Symmetrically, if $\out(G) = \mathscr{R}$, then $1 \ge_{\pf(\mathcal{U})} G$.
\end{lemma}
\begin{proof}
  Suppose that $\out(G) = \mathscr{L}$; the other case is symmetric.
  We proceed by induction on $G$.
  Since $\out(G) = \mathscr{L}$, the game $G$ is not a Right end, and Left wins going first on every $G^R$.
  If $G^R$ is a Left end, then $G^R \ge_{\pf(\mathcal{U})} 0$ by~\cref{thm:isEnd_right_zero_misereGE}.
  Otherwise, Left has a move to some $G^{RL}$ on which Right loses going first, so $\out(G^{RL}) = \mathscr{L}$, and $G^{RL} \ge_{\pf(\mathcal{U})} \overline{1}$ by induction.
  Hence~\cref{misereGE_intCast_of_forall_rightMoves} with $n = -1$ gives $G \ge_{\pf(\mathcal{U})} \overline{1}$.
\end{proof}

Combining these two lemmas with the $\mathscr{N}$-tipping point, we can now identify the integer that an end is equal to.

\begin{theorem}\label{isEnd_left_misereEQ_neg_NTippingPoint}
  If $\mathcal{U}$ is a blocking universe containing integers and $G \in \pf(\mathcal{U})$ is a Left end, then $G =_{\pf(\mathcal{U})} \overline{\ntip(G)}$.
  Symmetrically, if $G$ is a Right end, then $G =_{\pf(\mathcal{U})} \ntip(G)$.
\end{theorem}
\begin{proof}
  Suppose that $G$ is a Left end; the other case is symmetric.
  Set $n = \ntip(G)$.
  Since $\out(G) \in \{\mathscr{L}, \mathscr{N}\}$, we have $\out(G + n) = \mathscr{N}$.
  We will show $G \ge_{\pf(\mathcal{U})} \overline{n}$ and $\overline{n} \ge_{\pf(\mathcal{U})} G$.

  If $n = 0$, then $G + n \simeq G \ge_{\pf(\mathcal{U})} 0$ by~\cref{thm:isEnd_right_zero_misereGE} since $G$ is a Left end.
  Otherwise, $n >_{\mathbb{Z}} 0$, so Left's only move in $G + n$ is to $G + (n - 1)$ and is winning.
  Since $G + (n - 1)$ is $\mathscr{P}$-free, we have $\out(G + (n - 1)) = \mathscr{L}$.
  The only Left option of $G + (n + 1)$ is $G + n$, on which Right wins going first.
  Thus Left loses going first on $G + (n + 1)$, and thus $\out(G + (n + 1)) = \mathscr{R}$.
  Now $G + (n - 1) \ge_{\pf(\mathcal{U})} \overline{1}$ by~\cref{misereGE_neg_one_of_misereOutcome_L} since $\out(G + (n - 1)) = \mathscr{L}$, so $G + n \ge_{\pf(\mathcal{U})} 0$ by integer invertibility.

  In the other direction, \cref{misereGE_neg_one_of_misereOutcome_L} gives $1 \ge_{\pf(\mathcal{U})} G + (n + 1)$, so adding $\overline{1}$ gives $0 \ge_{\pf(\mathcal{U})} G + n$.
  Thus $G + n =_{\pf(\mathcal{U})} 0$, and adding $\overline{n}$ gives $G =_{\pf(\mathcal{U})} \overline{n}$.
\end{proof}

We will now show the total ordering of integers in blocking universes.

\begin{lemma}\label{thm:misereGE_of_int_le}
  If $\mathcal{A}$ is outcome-stable, contains integers, and is closed under integer addition and conjugation, and $n, m \in \mathbb{Z}$ satisfy $n \le_{\mathbb{Z}} m$, then $n \ge_{\pf(\mathcal{A})} m$.
  That is, larger integers are smaller modulo $\pf(\mathcal{A})$.
\end{lemma}
\begin{proof}
  Since $\ge_{\pf(\mathcal{A})}$ is transitive, by induction on $m - n$ it suffices to show $n \ge_{\pf(\mathcal{A})} n + 1$ for every $n \in \mathbb{Z}$.

  Suppose first that $n \ge_{\mathbb{Z}} 0$, and let $X \in \pf(\mathcal{A})$.
  Then $X + n \in \mathcal{A}$ since $\mathcal{A}$ is closed under integer addition, and $X + n$ is $\mathscr{P}$-free~\cite[Lemma 3.3 on p.~9]{davies:SumsPFreeForms:2025}, so $X + n \in \pf(\mathcal{A})$.
  Since $\out(1) = \mathscr{R}$, we have $0 \ge_{\pf(\mathcal{A})} 1$ by~\cref{thm:misereGE_zero_of_misereOutcome_L}, so $\out(X + n) \ge \out(X + n + 1)$ and thus $n \ge_{\pf(\mathcal{A})} n + 1$.

  Now suppose that $n \le_{\mathbb{Z}} -1$, and set $k = -(n + 1) \ge_{\mathbb{Z}} 0$, so that $k \ge_{\pf(\mathcal{A})} k + 1$ by the previous case.
  Conjugation reverses outcomes and $\pf(\mathcal{A})$ is closed under conjugation, so conjugating both sides reverses the inequality and gives $\overline{k + 1} \ge_{\pf(\mathcal{A})} \overline{k}$, that is, $n \ge_{\pf(\mathcal{A})} n + 1$.
\end{proof}

\subsection{The Comparison Test}\label{sec:the-comparison-test}

The promain test from~\cref{thm:misereGE_iff_promain_not_isEnd_left_right} holds in every outcome-stable integer-invertible universe, but it does not apply when $G$ is a Left end and $H$ is a Right end.
The following comparison test combines this promain test with~\cref{thm:misereGE_iff_promain_not_isEnd_left_left,thm:zero_misereGE_iff}, by cases on which of the two games are ends, which allows us to check for inequality using the maintenance and proviso in all cases.

\begin{theorem}\label{thm:misereGE_iff_promain}
  If $\mathcal{U}$ is a blocking universe containing integers and $G, H \in \pf(\mathcal{U})$, then $G \ge_{\pf(\mathcal{U})} H$ if and only if one of the following holds.
  \begin{enumerate}[label = (\arabic*)]
    \item\label{itm:test:zero-left} $G \simeq 0$, and either $\out(H) = \mathscr{R}$, or $\out(H) = \mathscr{N}$ and $(0, H_{\notRightEnd})$ is $\pf(\mathcal{U})$-promain (\cref{thm:zero_misereGE_iff});
    \item\label{itm:test:zero-right} $H \simeq 0$, and either $\out(G) = \mathscr{L}$, or $\out(G) = \mathscr{N}$ and $(G_{\notLeftEnd}, 0)$ is $\pf(\mathcal{U})$-promain (\cref{thm:zero_misereGE_iff});
    \item\label{itm:test:ends} $G$ is a Left end and $H$ is a Right end (\cref{thm:isEnd_right_zero_misereGE});
    \item\label{itm:test:left-end} $G$ is a non-zero Left end, $H$ is not a Right end, and $(\{\overline{1} \mid G^{\mathcal{R}}\}, H)$ is $\pf(\mathcal{U})$-promain (\cref{thm:misereGE_iff_promain_not_isEnd_left_left});
    \item\label{itm:test:right-end} $G$ is not a Left end, $H$ is a non-zero Right end, and $(G, \{H^{\mathcal{L}} \mid 1\})$ is $\pf(\mathcal{U})$-promain (\cref{thm:misereGE_iff_promain_not_isEnd_left_left});
    \item\label{itm:test:non-ends} $G$ is not a Left end, $H$ is not a Right end, and $(G, H)$ is $\pf(\mathcal{U})$-promain (\cref{thm:misereGE_iff_promain_not_isEnd_left_right}).
  \end{enumerate}
\end{theorem}

When both $G$ and $H$ are ends, there is a shortcut: take their literal integer forms $n$ and $m$ from~\cref{isEnd_left_misereEQ_neg_NTippingPoint}.
Then $G \ge_{\pf(\mathcal{U})} H$ if and only if $n \le_{\mathbb{Z}} m$ by~\cref{thm:misereGE_of_int_le}.

The proviso needs to be checked only in~\ref{itm:test:left-end}--\ref{itm:test:non-ends} of~\cref{thm:misereGE_iff_promain}, and it can be checked locally by~\cref{PFreeBlocking.strong_iff_winsGoingFirst}.
In~\ref{itm:test:zero-left} and~\ref{itm:test:zero-right} the proviso always holds: $0$ is both Left and Right strong, and $H_{\notRightEnd}$ and $G_{\notLeftEnd}$ have outcome $\mathscr{N}$ by~\cref{thm:misereEQ_dominated_not_isEnd_right}, so they are strong by~\cref{PFreeBlocking.strong_iff_winsGoingFirst}.
Hence the theorem yields a recursive test for $\ge_{\pf(\mathcal{U})}$.

\begin{corollary}\label{thm:misereGE-decidable}
  If $\mathcal{U}$ is a blocking universe containing integers, then the relation $\ge_{\pf(\mathcal{U})}$ is decidable.
\end{corollary}
\begin{proof}
  Let $G, H \in \pf(\mathcal{U})$.
  \Cref{thm:misereGE_iff_promain} reduces $G \ge_{\pf(\mathcal{U})} H$ to whether $G$ and $H$ are ends, to their outcomes, which are computable, and to the $\pf(\mathcal{U})$-promain conditions of the pair named in the applicable item among~\ref{itm:test:zero-left},~\ref{itm:test:zero-right} and~\ref{itm:test:left-end}--\ref{itm:test:non-ends}.
  The proviso of that pair is decided by~\cref{PFreeBlocking.strong_iff_winsGoingFirst}.
  Its maintenance conditions compare pairs of games of smaller total birthday than $G$ and $H$, so the recursion terminates: a game substituted for a non-zero end has birthday at most one larger than that end, and every maintenance condition either removes two moves from the pair, or removes one move from one game and replaces the other game, a non-zero end, by $1$ or $\overline{1}$.
\end{proof}

\section{Canonical Forms}\label{sec:canonical}

With the recursive comparison test in hand, our goal is now to develop a canonical form for the games in $\pf(\mathcal{U})$.
Equality modulo $\pf(\mathcal{U})$ is an equivalence relation, and we call $\{H \in \pf(\mathcal{U}) \mid H =_{\pf(\mathcal{U})} G\}$ the \emph{class} of $G \in \pf(\mathcal{U})$ modulo $\pf(\mathcal{U})$.
We will show that each class has a unique representative of smallest game tree size, and we will call it the canonical form.
As in normal play, we simplify games by deleting dominated options and bypassing reversible options, but reversing through an end needs special care.
A Left option $G^L$ of $G$ is \emph{reversible} modulo $\pf(\mathcal{U})$ if some $G^{LR} \in G^{L \mathcal{R}}$ satisfies $G \ge_{\pf(\mathcal{U})} G^{LR}$.
It is \emph{end-reversible} through $G^{LR}$ if $G^{LR}$ is a Left end and \emph{open-reversible} otherwise.
We first recall how to bypass an open-reversible option, then show that $\overline{1}$ can replace an end-reversible Left option.

\begin{lemma}\label{misereEQ_bypassLeft_of_reversible}
  If $\mathcal{A}$ is hereditary and $G^L$ has a Right reply $G^{LR}$ that is not a Left end and satisfies $G \ge_{\mathcal{A}} G^{LR}$, then $G =_{\mathcal{A}} \{G^{LR \mathcal{L}}, G^{\mathcal{L}} \setminus \{G^L\} \mid G^{\mathcal{R}}\}$.
\end{lemma}

Note that \cref{misereEQ_bypassLeft_of_reversible} is a stronger version of a result for universes~\cite[Theorem 21 on p.~11]{larsson:ProgressMisereDead:2018}; however, its proof only uses hereditary closure, so we do not reproduce it here.

\begin{lemma}\label{bypass_left_mem_and_misereEQ}
  If $\mathcal{U}$ is a blocking universe containing integers, $G \in \pf(\mathcal{U})$ is not a Right end, and $G^L$ is open-reversible through $G^{LR}$ modulo $\pf(\mathcal{U})$, then $\{G^{LR \mathcal{L}}, G^{\mathcal{L}} \setminus \{G^L\} \mid G^{\mathcal{R}}\} \in \pf(\mathcal{U})$.
\end{lemma}
\begin{proof}
  All options of the rebuilt form are subpositions of $G$ and thus are in $\pf(\mathcal{U})$.
  The outcome is not $\mathscr{P}$, since the value did not change by~\cref{misereEQ_bypassLeft_of_reversible}, and thus the membership holds by dicotic closure.
\end{proof}

\begin{lemma}\label{misereEQ_substitute_left_end}
  If $\mathcal{U}$ is a blocking universe containing integers, $G \in \pf(\mathcal{U})$ is not a Right end, and $G^L \in G^{\mathcal{L}}$ is end-reversible modulo $\pf(\mathcal{U})$ through $G^{LR}$, then $G =_{\pf(\mathcal{U})} \{\overline{1}, G^{\mathcal{L}} \setminus \{G^L\} \mid G^{\mathcal{R}}\} \in \pf(\mathcal{U})$.
\end{lemma}
\begin{proof}
  Let $H \simeq \{\overline{1}, G^{\mathcal{L}} \setminus \{G^L\} \mid G^{\mathcal{R}}\}$.

  We will show that $H \in \pf(\mathcal{U})$.
  Both option sets of $H$ are non-empty subsets of $\pf(\mathcal{U})$, so $H \in \mathcal{U}$ by dicotic closure.
  Left wins going first on $H$ by moving to $\overline{1}$, so the outcome is not $\mathscr{P}$, and thus $H \in \pf(\mathcal{U})$.

  Now we will show that $G \ge_{\pf(\mathcal{U})} H$ and $H \ge_{\pf(\mathcal{U})} G$ using maintenance and proviso (\cref{thm:misereGE_of_maintenance_proviso}).

  First we will show $G \ge_{\pf(\mathcal{U})} H$.
  Since $G^L$ is end-reversible through $G^{LR}$, we have $G \ge_{\pf(\mathcal{U})} G^{LR}$ and $G^{LR}$ is a Left end, so $G^{LR} \ge_{\pf(\mathcal{U})} 0$ by~\cref{thm:misereGE_iff_promain}~\ref{itm:test:ends}, and thus $G \ge_{\pf(\mathcal{U})} 0$.
  For Left maintenance, every Left option of $H$ other than $\overline{1}$ matches itself, and $\overline{1}$ satisfies Left maintenance via its Right option $0$, since $G \ge_{\pf(\mathcal{U})} 0$.

  Now we will show $H \ge_{\pf(\mathcal{U})} G$.
  For Left maintenance, every Left option of $G$ other than $G^L$ matches itself, so it suffices to show $H \ge_{\pf(\mathcal{U})} G^{LR}$, which gives Left maintenance for $G^L$ via its Right option $G^{LR}$.
  Taking the test game $0 \in \pf(\mathcal{U})$ in the definition of $G \ge_{\pf(\mathcal{U})} 0$ gives $\out(G) \ge \out(0) = \mathscr{N}$, so Left wins going first on $G$.
  Left also wins going first on $H$, and as the outcome of Right going first depends only on the Right options, $\out(G) = \out(H)$.

  If $G^{LR} \not\simeq 0$, then $G^{LR}$ is a non-zero Left end, so it is not a Right end, and $G$ and $H$ are not Left ends.
  Thus $G \ge_{\pf(\mathcal{U})} G^{LR}$ and $H \ge_{\pf(\mathcal{U})} G^{LR}$ are decided by~\cref{thm:misereGE_iff_promain}~\ref{itm:test:non-ends}.
  Left maintenance is vacuous for both pairs, since $G^{LR}$ has no Left options, and Right maintenance for $(H, G^{LR})$ is the same condition as Right maintenance for $(G, G^{LR})$, since $G$ and $H$ have the same Right options.
  The Right proviso is vacuous, as $H$ is not a Right end, and the Left proviso requires $H$ to be Left $\pf(\mathcal{U})$-strong, which holds by~\cref{PFreeBlocking.strong_iff_winsGoingFirst} since Left wins going first on $H$.
  Thus $(H, G^{LR})$ is $\pf(\mathcal{U})$-promain, and $H \ge_{\pf(\mathcal{U})} G^{LR}$.

  If $G^{LR} \simeq 0$, then $G \ge_{\pf(\mathcal{U})} 0$ and we show $H \ge_{\pf(\mathcal{U})} 0$ using~\cref{thm:misereGE_iff_promain}~\ref{itm:test:zero-right}.
  If $\out(H) = \mathscr{L}$, this holds directly.
  Otherwise $\out(G) = \out(H) = \mathscr{N}$, so $(G_{\notLeftEnd}, 0)$ is $\pf(\mathcal{U})$-promain, and we show that $(H_{\notLeftEnd}, 0)$ is $\pf(\mathcal{U})$-promain.
  Left maintenance is vacuous since $0$ has no Left options, and Right maintenance for $(H_{\notLeftEnd}, 0)$ is the same condition as for $(G_{\notLeftEnd}, 0)$, since $H_{\notLeftEnd}$ and $G_{\notLeftEnd}$ have the same Right options.
  By~\cref{thm:misereEQ_dominated_not_isEnd_right}, $H_{\notLeftEnd} =_{\pf(\mathcal{U})} H$ is $\mathscr{P}$-free with outcome $\mathscr{N}$, so Left wins going first on it and it is Left $\pf(\mathcal{U})$-strong by~\cref{PFreeBlocking.strong_iff_winsGoingFirst}, which gives the Left proviso.
  The Right proviso holds since $0$ is Right $\pf(\mathcal{U})$-strong, as Right wins going first on every Right end.
  Thus $H \ge_{\pf(\mathcal{U})} 0$ by~\cref{thm:misereGE_iff_promain}~\ref{itm:test:zero-right}.
\end{proof}

We now use these equalities to study the smallest representatives of each equivalence class.

\begin{definition}\label{treeSize}
  The \emph{tree size} of a game $G$, denoted $|G|$, is
  \[
    |G| = 1 + \sum_{G^L \in G^{\mathcal{L}}} |G^L| + \sum_{G^R \in G^{\mathcal{R}}} |G^R|.
  \]
\end{definition}
That is, $|G|$ is the number of nodes in the game tree of $G$; for example, $|n| = |\overline{n}| = n + 1$ for $n \in \mathbb{N}$.
Tree size is defined on literal forms and is not invariant under equality: equal games can have different tree sizes.
We measure simplicity by game tree size rather than birthday: for example, $\overline{2} =_{\pf(\mathcal{B})} \{\overline{1} \mid \overline{1}\}$, and both forms have birthday $2$, but their tree sizes are $3$ and $5$, respectively.
We first show that each literal integer is the unique smallest representative of its class.

\begin{lemma}\label{treeSize_neg_natCast_lt_of_misereEQ_of_ne}
  If $\mathcal{U}$ is a blocking universe containing integers, $G \in \pf(\mathcal{U})$, $n \in \mathbb{N}$, and $G =_{\pf(\mathcal{U})} \overline{n}$, then $|G| \ge_{\mathbb{Z}} n + 1$, with equality only if $G \simeq \overline{n}$.
  The mirror statement holds for $n$.
\end{lemma}
\begin{proof}
  We prove the statement for $\overline{n}$; the statement for $n$ is symmetric.
  We prove the following two claims for all $X \in \mathcal{M}$ and $b \in \mathbb{N}$ by simultaneous induction on $|X| + b$.
  \begin{enumerate}[label= (\roman*)]
    \item\label{itm:tree-size:i} If $|X| \le_{\mathbb{Z}} b + 2$ and $X \not\simeq \overline{b+1}$, then Right wins going first on $X + b$.
    \item\label{itm:tree-size:ii} If $|X| \le_{\mathbb{Z}} b + 1$ and $X \not\simeq \overline{b}$, then Left loses going first on $X + b$.
  \end{enumerate}

  For~\ref{itm:tree-size:i}, suppose that $|X| \le_{\mathbb{Z}} b + 2$ and $X \not\simeq \overline{b+1}$.
  If $X$ is a Right end, Right wins immediately.
  Otherwise, pick a Right option $X^R \in X^{\mathcal{R}}$, so that $|X^R| \le_{\mathbb{Z}} |X| - 1 \le_{\mathbb{Z}} b + 1$.
  If $X^R \simeq \overline{b}$, then $|X^R| = b + 1$, which forces $X^R$ to be the only option of $X$, so $X \simeq \{\mid\overline{b}\} \simeq \overline{b+1}$, a contradiction.
  Thus $X^R \not\simeq \overline{b}$, and by~\ref{itm:tree-size:ii} Left loses going first on $X^R + b$, so Right wins going first on $X + b$ by moving there.

  For~\ref{itm:tree-size:ii}, suppose that $|X| \le_{\mathbb{Z}} b + 1$ and $X \not\simeq \overline{b}$.
  If $b = 0$, then $|X| \le_{\mathbb{Z}} 1$ forces $X \simeq 0$, contrary to $X \not\simeq \overline{b}$.
  Otherwise $b >_{\mathbb{Z}} 0$, so $X + b$ is not a Left end, and we show that every Left move from $X + b$ is losing.
  If Left moves to some $X^L + b$, then $|X^L| \le_{\mathbb{Z}} b$, so $X^L \not\simeq \overline{b + 1}$, since $|\overline{b + 1}| = b + 2$; thus Right wins going first on $X^L + b$ by~\ref{itm:tree-size:i}, applied with $b$.
  If Left instead moves to $X + (b - 1)$, then $|X| \le_{\mathbb{Z}} (b - 1) + 2$ and $X \not\simeq \overline{(b - 1) + 1}$, so Right wins going first on $X + (b - 1)$ by~\ref{itm:tree-size:i}, applied with $b - 1$.

  Now we prove the lemma.
  Since $G =_{\pf(\mathcal{U})} \overline{n}$ and $n \in \pf(\mathcal{U})$, we have $\out(G + n) = \out(\overline{n} + n) = \mathscr{N}$ by integer invertibility.
  Suppose, for the sake of contradiction, that $|G| \le_{\mathbb{Z}} n + 1$ and $G \not\simeq \overline{n}$.
  Then~\ref{itm:tree-size:ii} with $X = G$ and $b = n$ shows that Left loses going first on $G + n$, which is a contradiction.
  Therefore, if $|G| \le_{\mathbb{Z}} n + 1$, then $G \simeq \overline{n}$.
\end{proof}

We now define a single reduction step, which preserves the value and, unless it leaves the game unchanged, strictly decreases the tree size.

\begin{definition}\label{localStep}
  Let $\mathcal{U}$ be a blocking universe containing integers.
  For $G \in \pf(\mathcal{U})$ we define $\stepFn(G)$ by the first of the following cases that applies, where the cases~\ref{itm:step:dominated}--\ref{itm:step:option} are tried first for Left options and then for their mirrors for Right options, and the options involved are chosen in some arbitrary but fixed order.
  \begin{enumerate}[label = (\arabic*)]
    \item\label{itm:step:integer} If $G =_{\pf(\mathcal{U})} n$ for an integer $n$, then $\stepFn(G) = n$.
    \item\label{itm:step:dominated} If $G^{L_1} \not\simeq G^{L_2}$ are Left options of $G$ with $G^{L_2} \ge_{\pf(\mathcal{U})} G^{L_1}$, then $\stepFn(G) = \{G^{\mathcal{L}} \setminus \{G^{L_1}\} \mid G^{\mathcal{R}}\}$.
    \item\label{itm:step:bypass} If $G^L$ is open-reversible through $G^{LR}$ modulo $\pf(\mathcal{U})$, then $\stepFn(G) = \{G^{LR \mathcal{L}}, G^{\mathcal{L}} \setminus \{G^L\} \mid G^{\mathcal{R}}\}$.
    \item\label{itm:step:substitute} If $G^L \not\simeq \overline{1}$ is end-reversible modulo $\pf(\mathcal{U})$, then $\stepFn(G) = \{\overline{1}, G^{\mathcal{L}} \setminus \{G^L\} \mid G^{\mathcal{R}}\}$.
    \item\label{itm:step:option} If $\stepFn(G^L) \not\simeq G^L$, then $\stepFn(G) = \{\stepFn(G^L), G^{\mathcal{L}} \setminus \{G^L\} \mid G^{\mathcal{R}}\}$.
    \item\label{itm:step:none} Otherwise, $\stepFn(G) = G$.
  \end{enumerate}
  We say that $G$ is \emph{irreducible} if $\stepFn(G) \simeq G$.
\end{definition}

By~\cref{isEnd_left_misereEQ_neg_NTippingPoint}, every end is equal to an integer, so cases~\ref{itm:step:dominated}--\ref{itm:step:option} only apply to non-ends.

We show by induction on tree size that $\stepFn(G) \in \pf(\mathcal{U})$ and $\stepFn(G) =_{\pf(\mathcal{U})} G$.
Both claims hold in case~\ref{itm:step:integer} as integers are in $\pf(\mathcal{U})$, and in case~\ref{itm:step:none} trivially.
In cases~\ref{itm:step:bypass} and~\ref{itm:step:substitute} both claims hold by~\cref{misereEQ_bypassLeft_of_reversible,bypass_left_mem_and_misereEQ,misereEQ_substitute_left_end}.
In cases~\ref{itm:step:dominated} and~\ref{itm:step:option}, $\stepFn(G)$ is obtained by removing a dominated option or replacing an option by an equal one, so both claims follow from maintenance and proviso (\cref{thm:misereGE_of_maintenance_proviso}) and dicotic closure.

\begin{lemma}\label{LocalStep.treeSize_lt}
  If $\mathcal{U}$ is a blocking universe containing integers, $G \in \pf(\mathcal{U})$, and $\stepFn(G) \not\simeq G$, then $|\stepFn(G)| <_{\mathbb{Z}} |G|$.
\end{lemma}
\begin{proof}
  We induct on $|G|$ and consider the case that defines $\stepFn(G)$; the mirror cases are symmetric, and case~\ref{itm:step:none} does not apply as $\stepFn(G) \not\simeq G$.
  For~\ref{itm:step:integer}, $|n| <_{\mathbb{Z}} |G|$ by~\cref{treeSize_neg_natCast_lt_of_misereEQ_of_ne}.
  For~\ref{itm:step:dominated}, removing $G^{L_1}$ decreases the size by $|G^{L_1}|$.
  For~\ref{itm:step:bypass}, the inserted options $G^{LR\mathcal{L}}$ have total size at most $|G^{LR}| - 1$, and $|G^{LR}| <_{\mathbb{Z}} |G^L|$.
  For~\ref{itm:step:substitute}, $G^L$ has the Right option $G^{LR}$, so $|G^L| \ge_{\mathbb{Z}} 2$ with equality only for $G^L \simeq \overline{1}$, and thus $|G^L| >_{\mathbb{Z}} 2 = |\overline{1}|$.
  For~\ref{itm:step:option}, $|\stepFn(G^L)| <_{\mathbb{Z}} |G^L|$ by induction, so the size decreases, even if $\stepFn(G^L)$ is already a Left option of $G$.
\end{proof}

The proof of~\cref{LocalStep.treeSize_lt} shows that cases~\ref{itm:step:dominated}--\ref{itm:step:option} always change the game, so an irreducible $G$ is given by case~\ref{itm:step:integer} or~\ref{itm:step:none}.
In the first case $G$ is literally an integer, and in particular every irreducible end is a literal integer.
In the second case $G$ is not an end, its options are irreducible, distinct Left options are incomparable modulo $\pf(\mathcal{U})$, and every reversible Left option is $\overline{1}$ and reverses only through Left ends, and the mirror statements hold for Right options.

As in the reduced-form argument for $\mathcal{E}$~\cite[Theorem 23 on pp.~259--261]{larsson:ReversibilityCanonicalForm:2025}, the key to uniqueness is to match options: each Left option of either of two equal irreducible non-ends must be equal to a Left option of the other, and likewise for Right options.

\begin{lemma}\label{option_equivalent}
  If $\mathcal{U}$ is a blocking universe containing integers, and $G, H \in \pf(\mathcal{U})$ are irreducible non-ends with $G =_{\pf(\mathcal{U})} H$, then each Left option of either game is equal modulo $\pf(\mathcal{U})$ to a Left option of the other game.
  The mirror statement holds for Right options.
\end{lemma}
\begin{proof}
  We first show that for every $H^{L_1} \in H^{\mathcal{L}}$ there is a $G^L \in G^{\mathcal{L}}$ with $G^L \ge_{\pf(\mathcal{U})} H^{L_1}$.
  If $H^{L_1} \not\simeq \overline{1}$, then Left maintenance for $G \ge_{\pf(\mathcal{U})} H$, which holds by~\cref{thm:misereGE_iff_promain_not_isEnd_left_right}, gives either such an option $G^L$ or a Right reply $H^{L_1 R}$ with $G \ge_{\pf(\mathcal{U})} H^{L_1 R}$.
  The latter would reverse $H^{L_1}$ in $H$, since $G =_{\pf(\mathcal{U})} H$, which is impossible as $H$ is irreducible.

  If $H^{L_1} \simeq \overline{1}$, then Left wins going first on $H$ by moving to $H^{L_1}$, so Left wins going first on both $H$ and $G$.
  Since $G$ is not a Left end, it has a winning Left option $G^L$.
  Now $\out(G^L) = \mathscr{L}$, so $G^L \ge_{\pf(\mathcal{U})} \overline{1}$ by~\cref{misereGE_neg_one_of_misereOutcome_L}.

  The hypotheses are symmetric in $G$ and $H$, so there is also some $H^{L_2} \in H^{\mathcal{L}}$ with $H^{L_2} \ge_{\pf(\mathcal{U})} G^L \ge_{\pf(\mathcal{U})} H^{L_1}$.
  Distinct Left options of $H$ are incomparable, so $H^{L_1} \simeq H^{L_2}$, and thus $H^{L_1} =_{\pf(\mathcal{U})} G^L$.
  The Right-hand statement follows by a mirror argument.
\end{proof}

\begin{theorem}\label{IsCanonical.eq_of_misereEQ}
  If $\mathcal{U}$ is a blocking universe containing integers, and $G, H \in \pf(\mathcal{U})$ are irreducible with $G =_{\pf(\mathcal{U})} H$, then $G \simeq H$.
\end{theorem}
\begin{proof}
  We induct on $|G| + |H|$.
  If $G =_{\pf(\mathcal{U})} n$ for an integer $n$, then $G \simeq n \simeq H$, since both games are irreducible.
  By~\cref{isEnd_left_misereEQ_neg_NTippingPoint} this covers the case in which either game is an end.

  Otherwise, both games are non-ends, and by~\cref{option_equivalent} every Left option $G^L$ is equal modulo $\pf(\mathcal{U})$ to some $H^L$.
  These options are irreducible and $|G^L| + |H^L| <_{\mathbb{Z}} |G| + |H|$, so $G^L \simeq H^L$ by induction.
  Thus every Left option of $G$ is a Left option of $H$, and by the same argument with $G$ and $H$ interchanged, and for Right options, $G$ and $H$ have the same options, so $G \simeq H$.
\end{proof}

We call a game in $\pf(\mathcal{U})$ \emph{minimal} if no game in $\pf(\mathcal{U})$ equal to it modulo $\pf(\mathcal{U})$ has smaller tree size.
As $\stepFn(G) =_{\pf(\mathcal{U})} G$ and $\stepFn(G) \in \pf(\mathcal{U})$, \cref{LocalStep.treeSize_lt} shows that minimal games are irreducible, and every class has a minimal game since tree sizes are positive integers.

\begin{corollary}\label{exists_simplest}
  If $\mathcal{U}$ is a blocking universe containing integers and $G \in \pf(\mathcal{U})$, then there is a unique irreducible game $C \in \pf(\mathcal{U})$ with $G =_{\pf(\mathcal{U})} C$, and every $H \in \pf(\mathcal{U})$ with $H =_{\pf(\mathcal{U})} G$ and $H \not\simeq C$ satisfies $|C| <_{\mathbb{Z}} |H|$.
\end{corollary}
\begin{proof}
  Let $C$ be a minimal game equal to $G$ modulo $\pf(\mathcal{U})$; it is irreducible, and it is the only irreducible game in its class by~\cref{IsCanonical.eq_of_misereEQ}.
  If $H \in \pf(\mathcal{U})$ with $H =_{\pf(\mathcal{U})} G$ satisfies $|H| \le_{\mathbb{Z}} |C|$, then $H$ is also minimal, and hence irreducible, so $H \simeq C$.
\end{proof}

We call $C$ the \emph{canonical form} of $G$ modulo $\pf(\mathcal{U})$.
Iterating $\stepFn$ on $G$ strictly decreases the tree size until it reaches an irreducible game by~\cref{LocalStep.treeSize_lt}, and this game is the canonical form of $G$ by~\cref{exists_simplest}.
Each step can be computed: the rules compare games modulo $\pf(\mathcal{U})$, which is decidable by~\cref{thm:misereGE-decidable}, and in case~\ref{itm:step:integer} only the finitely many integers $n$ with $|n| \le_{\mathbb{Z}} |G|$ need to be checked by~\cref{treeSize_neg_natCast_lt_of_misereEQ_of_ne}.

Finally, we compare the orders and canonical forms obtained from different blocking universes.
For games in the smaller universe, enlarging the universe does not change the result of the comparison test.

\begin{lemma}\label{misereGE_pfree_iff_of_subset}
  If $\mathcal{V} \subseteq \mathcal{U}$ are blocking universes containing integers and $G, H \in \pf(\mathcal{V})$, then $G \ge_{\pf(\mathcal{V})} H$ if and only if $G \ge_{\pf(\mathcal{U})} H$.
\end{lemma}
\begin{proof}
  The ``$\Leftarrow$'' direction holds since $\pf(\mathcal{V}) \subseteq \pf(\mathcal{U})$.
  For ``$\Rightarrow$'', apply the recursive comparison test of~\cref{thm:misereGE_iff_promain} modulo both sets.
  The replacements of ends and the deletion of end options depend only on the forms, and all resulting games remain in $\pf(\mathcal{V})$.
  By~\cref{PFreeBlocking.strong_iff_winsGoingFirst} the proviso depends only on who wins going first, so it is identical for both sets.
  The maintenance conditions reduce to comparisons of smaller total birthday; thus, by induction, the two tests give the same result.
\end{proof}

Let $\mathcal{U}$ be a blocking universe containing integers.
Then $\pf(\mathcal{U}) \subseteq \pf(\mathcal{B})$, so a game $G \in \pf(\mathcal{U})$ has a canonical form modulo $\pf(\mathcal{U})$ and another one modulo $\pf(\mathcal{B})$, and a priori these could differ: the comparisons modulo $\pf(\mathcal{U})$ use fewer test games, and the canonical form modulo $\pf(\mathcal{B})$ need not lie in $\mathcal{U}$.
We show that neither happens.
The key observation is that the ends of an irreducible game are literal integers and all its other subpositions have both Left and Right options, so it can be built from integers by dicotic closure alone.

\begin{theorem}\label{exists_isCanonical_mem_pfreeSubset}
  If $\mathcal{U}$ is a blocking universe containing integers and $G \in \pf(\mathcal{B})$, then the canonical form $C$ of $G$ modulo $\pf(\mathcal{B})$ is in $\pf(\mathcal{U})$ and $G =_{\pf(\mathcal{U})} C$.
\end{theorem}
\begin{proof}
  We show by induction on tree size that every irreducible game $X \in \pf(\mathcal{B})$ is in $\mathcal{U}$.
  If $X$ is an end, then it is a literal integer, so $X \in \mathcal{U}$.
  Otherwise, the options of $X$ are irreducible, so they are in $\mathcal{U}$ by induction, and $X \in \mathcal{U}$ by dicotic closure.
  Since $C$ is $\mathscr{P}$-free, $C \in \pf(\mathcal{U})$.
  Since $G =_{\pf(\mathcal{B})} C$ and $\pf(\mathcal{U}) \subseteq \pf(\mathcal{B})$, restricting the test games gives $G =_{\pf(\mathcal{U})} C$, without requiring $G \in \pf(\mathcal{U})$.
\end{proof}

If moreover $G \in \pf(\mathcal{U})$, then $C$ is also the canonical form of $G$ modulo $\pf(\mathcal{U})$.
Indeed, by~\cref{misereGE_pfree_iff_of_subset} every game in $\pf(\mathcal{U})$ equal to $G$ modulo $\pf(\mathcal{U})$ is also equal to it modulo $\pf(\mathcal{B})$, so $C$ is minimal modulo $\pf(\mathcal{U})$ by~\cref{exists_simplest} applied to $\mathcal{B}$, and hence it is the canonical form modulo $\pf(\mathcal{U})$ by~\cref{exists_simplest} applied to $\mathcal{U}$.
Thus the canonical form is independent of the choice of blocking universe containing integers.

The \emph{universal closure} of a set of games is the smallest universe containing it.
Let $\mathcal{D}(1)$ denote the universal closure of $\{1\}$.
It contains the integers, since it contains $1$ and is closed under addition and conjugation, and it is contained in every universe containing $1$, in particular in $\mathcal{B}$ and in $\mathcal{E}$.
As every universe containing integers contains $1$, $\mathcal{D}(1)$ is the smallest universe containing integers, and the canonical forms of $\mathscr{P}$-free blocking games lie in it.

\begin{corollary}\label{exists_pfreeUniversalClosure_one_misereEQ}
  If $G \in \pf(\mathcal{B})$, then its canonical form $C$ and all subpositions of $C$ are in $\mathcal{D}(1)$, and $G =_{\pf(\mathcal{B})} C$.
\end{corollary}
\begin{proof}
  The set $\mathcal{D}(1)$ is a blocking universe containing integers; thus, \cref{exists_isCanonical_mem_pfreeSubset} gives $C \in \pf(\mathcal{D}(1))$, and heredity gives the same for all subpositions of $C$.
  The equality $G =_{\pf(\mathcal{B})} C$ holds by the definition of $C$.
\end{proof}

In particular, every game in $\pf(\mathcal{B})$ has a dead-ending canonical form.

\section{Conclusion and Future Work}

Let $\mathcal{U}$ be a blocking universe containing integers.
\Cref{thm:misereGE_iff_promain} gives a recursive test for the order of $\mathscr{P}$-free games modulo $\pf(\mathcal{U})$.
Maintenance and proviso decide the order modulo every universe, but modulo $\pf(\mathcal{U})$ maintenance is necessary only when neither game is an end of the relevant type (\cref{thm:misereGE_iff_promain_not_isEnd_left_right}).
We recover it by replacing the games being compared with equal games: a non-zero Right end has $1$ added as a Right option, and the Left options that are Right ends are deleted, together with the mirror operations.
Ends are well understood: every end is equal to an integer (\cref{isEnd_left_misereEQ_neg_NTippingPoint}), which is determined by its tipping points.
Since the replacements are computable and the proviso depends only on outcomes, the order is decidable (\cref{thm:misereGE-decidable}).

The comparison test leads to canonical forms.
Besides deleting dominated options and bypassing open-reversible options, as in normal play, we replace end-reversible options by $\overline{1}$ or $1$ and replace games equal to integers by those integers.
These reductions strictly decrease the tree size, and two equal games admitting no reduction are identical, so each class modulo $\pf(\mathcal{U})$ has a unique smallest representative (\cref{exists_simplest}).
The canonical form is the same for every blocking universe containing integers, and it lies in the universal closure of $1$ (\cref{exists_isCanonical_mem_pfreeSubset,exists_pfreeUniversalClosure_one_misereEQ}); in particular, every $\mathscr{P}$-free blocking game is equal to a dead-ending one.
The appendix shows the Hasse diagrams of the $\mathscr{P}$-free blocking games, in canonical form, born by day 3 and by day 4 (\cref{fig:hasse-day3,fig:hasse-day4}).

There are still several open cases when it comes to comparison in mis\`ere universes, the main one being the following.

\begin{problem}\label{prob:no-integers}
Is there a recursive comparison test for the $\mathscr{P}$-free games of the dicot universe, or of other universes that do not contain the integers?
\end{problem}

Our test uses the integers in an essential way: the games $1$ and $\overline{1}$ replace the missing options of ends, and the tipping points are defined by adding integers.
A universe contains the integers as soon as it contains $1$.
The games with no subposition identical to $1$ or $\overline{1}$ form a universe, because a sum of two games is the form $1$ only if one summand is $1$ and the other is $0$; so the universes without integers are exactly the universes contained in this one.
Besides the dicot universe, they include, for example, the smallest universe containing $\{\mid *\}$, which has a Left end other than $0$.

\printbibliography{}

\appendix%
\crefalias{section}{appendix}%

\section{\texorpdfstring{$\pf(\mathcal{B})$}{pf(B)} Hasse Diagrams}

The Hasse diagrams were generated using \verb|cgt-tools|~\cite{maciosowski:Cgttools:}.

\begin{figure}[H]
  \begin{center}
    \begin{tikzpicture}[scale=0.6]
      \input{day3}
    \end{tikzpicture}
  \end{center}
  \caption{Hasse diagram of $\pf(\mathcal{B})$ games born by day 3 up to the canonical form.}\label{fig:hasse-day3}
\end{figure}

\begin{figure}[H]
  \begin{center}
    \begin{tikzpicture}[scale=0.45,every node/.style={scale=0.8}]
      \input{day4}
    \end{tikzpicture}
  \end{center}
  \caption{Hasse diagram of $\pf(\mathcal{B})$ games born by day 4 up to the canonical form.}\label{fig:hasse-day4}
\end{figure}

\section{Formalisation}\label{ax:lean}

All of the results in this paper are formalised in Lean~4 in the repository \url{\leanrepo}.
The following table links each result with the Lean theorem source and its entry on this paper's documentation page.
The Lean source links are locked to the \href{\leanrepo/tree/\leanrev}{\expandafter\nolinkurl\expandafter{\leanrev}} revision of the repository.

  {\small
    \begin{longtable}{@{}>{\raggedright\arraybackslash}p{0.18\textwidth} >{\raggedright\arraybackslash}p{0.49\textwidth} >{\raggedright\arraybackslash}p{0.26\textwidth}@{}}
      \toprule
      Result                                                                  & Lean declaration                                                                                                                                                                                                                                                                                  & Documentation                                                                                                                                                                                                                                              \\
      \midrule
      \endhead
      \cref{def:MisereGE}                                                     & \href{\leanrepo/blob/\leanrev/CGT/Form/Misere/Outcome.lean\#L415}{\nolinkurl{Form.Misere.Outcome.MisereGE}}\par \href{\leanrepo/blob/\leanrev/CGT/Form/Misere/Outcome.lean\#L380}{\nolinkurl{Form.Misere.Outcome.MisereEQ}}                                                                       & \href{\leanlitpage\#\leanlitns.definition_1_1_ge}{\nolinkurl{definition_1_1_ge}}\par \href{\leanlitpage\#\leanlitns.definition_1_1_eq}{\nolinkurl{definition_1_1_eq}}                                                                                      \\
      \cref{def:universe}                                                     & \href{\leanrepo/blob/\leanrev/CGT/Misere/Universe.lean\#L21}{\nolinkurl{Universe}}                                                                                                                                                                                                                & \href{\leanlitpage\#\leanlitns.definition_1_2}{\nolinkurl{definition_1_2}}                                                                                                                                                                                 \\
      \cref{def:Strong}                                                       & \href{\leanrepo/blob/\leanrev/CGT/Misere/Hereditary/MaintenanceProviso.lean\#L74}{\nolinkurl{Form.Strong}}                                                                                                                                                                                        & \href{\leanlitpage\#\leanlitns.definition_1_3}{\nolinkurl{definition_1_3}}                                                                                                                                                                                 \\
      \cref{def:Proviso}                                                      & \href{\leanrepo/blob/\leanrev/CGT/Misere/Hereditary/MaintenanceProviso.lean\#L143}{\nolinkurl{Form.Proviso}}                                                                                                                                                                                      & \href{\leanlitpage\#\leanlitns.definition_1_4}{\nolinkurl{definition_1_4}}                                                                                                                                                                                 \\
      \cref{def:Maintenance}                                                  & \href{\leanrepo/blob/\leanrev/CGT/Misere/Hereditary/MaintenanceProviso.lean\#L25}{\nolinkurl{Form.Maintenance}}                                                                                                                                                                                   & \href{\leanlitpage\#\leanlitns.definition_1_5}{\nolinkurl{definition_1_5}}                                                                                                                                                                                 \\
      \cref{def:promain}                                                      & \href{\leanrepo/blob/\leanrev/CGT/Misere/Comparison.lean\#L65}{\nolinkurl{Form.Promain.Test}}                                                                                                                                                                                                     & \href{\leanlitpage\#\leanlitns.definition_1_6}{\nolinkurl{definition_1_6}}                                                                                                                                                                                 \\
      \cref{thm:absolute-fundamental-thm}                                     & \href{\leanrepo/blob/\leanrev/CGT/Misere/Comparison.lean\#L596}{\nolinkurl{Form.Promain.of_universe}}                                                                                                                                                                                             & \href{\leanlitpage\#\leanlitns.theorem_1_7}{\nolinkurl{theorem_1_7}}                                                                                                                                                                                       \\
      \cref{thm:proviso_left_of_misereGE}                                     & \href{\leanrepo/blob/\leanrev/CGT/Misere/Hereditary/MaintenanceProviso.lean\#L348}{\nolinkurl{Form.proviso_left_of_misereGE}}\par \href{\leanrepo/blob/\leanrev/CGT/Misere/Hereditary/MaintenanceProviso.lean\#L337}{\nolinkurl{Form.proviso_right_of_misereGE}}                                  & \href{\leanlitpage\#\leanlitns.lemma_1_8_left}{\nolinkurl{lemma_1_8_left}}\par \href{\leanlitpage\#\leanlitns.lemma_1_8_right}{\nolinkurl{lemma_1_8_right}}                                                                                                \\
      \cref{thm:misereGE_of_maintenance_proviso}                              & \href{\leanrepo/blob/\leanrev/CGT/Misere/Hereditary/MaintenanceProviso.lean\#L361}{\nolinkurl{Form.Hereditary.misereGE_of_maintenance_proviso}}                                                                                                                                                   & \href{\leanlitpage\#\leanlitns.lemma_1_9}{\nolinkurl{lemma_1_9}}                                                                                                                                                                                           \\
      \cref{def:outcome-stable}                                               & \href{\leanrepo/blob/\leanrev/CGT/Misere/OutcomeStable.lean\#L30}{\nolinkurl{OutcomeStable}}                                                                                                                                                                                                      & \href{\leanlitpage\#\leanlitns.definition_1_10}{\nolinkurl{definition_1_10}}                                                                                                                                                                               \\
      \cref{def:integer-invertible}                                           & \href{\leanrepo/blob/\leanrev/CGT/Misere/IntegerInvertible.lean\#L30}{\nolinkurl{IntegerInvertible}}                                                                                                                                                                                              & \href{\leanlitpage\#\leanlitns.definition_1_11}{\nolinkurl{definition_1_11}}                                                                                                                                                                               \\
      \cref{def:tipping-points}                                               & \href{\leanrepo/blob/\leanrev/CGT/Misere/TippingPoints.lean\#L200}{\nolinkurl{RTippingPoint}}\par \href{\leanrepo/blob/\leanrev/CGT/Misere/TippingPoints.lean\#L214}{\nolinkurl{LTippingPoint}}\par \href{\leanrepo/blob/\leanrev/CGT/Misere/TippingPoints.lean\#L155}{\nolinkurl{NTippingPoint}} & \href{\leanlitpage\#\leanlitns.definition_1_12_R}{\nolinkurl{definition_1_12_R}}\par \href{\leanlitpage\#\leanlitns.definition_1_12_L}{\nolinkurl{definition_1_12_L}}\par \href{\leanlitpage\#\leanlitns.definition_1_12_N}{\nolinkurl{definition_1_12_N}} \\
      \cref{def:downlinked}                                                   & \href{\leanrepo/blob/\leanrev/CGT/Misere/Separation.lean\#L51}{\nolinkurl{Form.Downlinked}}                                                                                                                                                                                                       & \href{\leanlitpage\#\leanlitns.definition_2_1}{\nolinkurl{definition_2_1}}                                                                                                                                                                                 \\
      \cref{thm:not_downlinked_left_option_of_misereGE}                       & \href{\leanrepo/blob/\leanrev/CGT/Misere/Comparison.lean\#L438}{\nolinkurl{Form.not_downlinked_left_option_of_misereGE}}\par \href{\leanrepo/blob/\leanrev/CGT/Misere/Comparison.lean\#L460}{\nolinkurl{Form.not_downlinked_right_option_of_misereGE}}                                            & \href{\leanlitpage\#\leanlitns.lemma_2_2_i}{\nolinkurl{lemma_2_2_i}}\par \href{\leanlitpage\#\leanlitns.lemma_2_2_ii}{\nolinkurl{lemma_2_2_ii}}                                                                                                            \\
      \cref{thm:downlinked_iff_universe}                                      & \href{\leanrepo/blob/\leanrev/CGT/Misere/Comparison.lean\#L587}{\nolinkurl{Form.instDownlinkingUniverse}}                                                                                                                                                                                         & \href{\leanlitpage\#\leanlitns.lemma_2_3}{\nolinkurl{lemma_2_3}}                                                                                                                                                                                           \\
      \cref{thm:separating_pair_of_right_iff_left}                            & \href{\leanrepo/blob/\leanrev/CGT/Misere/PFreeBlocking.lean\#L790}{\nolinkurl{PFree.separating_pair_of_right_iff_left}}                                                                                                                                                                           & \href{\leanlitpage\#\leanlitns.lemma_2_4}{\nolinkurl{lemma_2_4}}                                                                                                                                                                                           \\
      \cref{thm:misereGE_zero_of_misereOutcome_L}                             & \href{\leanrepo/blob/\leanrev/CGT/Misere/OutcomeStable.lean\#L1118}{\nolinkurl{OutcomeStable.misereGE_zero_of_misereOutcome_L}}                                                                                                                                                                   & \href{\leanlitpage\#\leanlitns.lemma_2_5}{\nolinkurl{lemma_2_5}}                                                                                                                                                                                           \\
      Mirror of \cref{thm:misereGE_zero_of_misereOutcome_L}                   & \href{\leanrepo/blob/\leanrev/CGT/Misere/OutcomeStable.lean\#L1283}{\nolinkurl{OutcomeStable.misereGE_zero_of_misereOutcome_R}}                                                                                                                                                                   & \href{\leanlitpage\#\leanlitns.lemma_2_5_mirror}{\nolinkurl{lemma_2_5_mirror}}                                                                                                                                                                             \\
      \cref{thm:exists_leftMove_misereGE_zero_of_misereOutcome_add_neg_one_L} & \href{\leanrepo/blob/\leanrev/CGT/Misere/OutcomeStable.lean\#L1223}{\nolinkurl{OutcomeStable.exists_leftMove_misereGE_zero_of_misereOutcome_add_neg_one_L}}                                                                                                                                       & \href{\leanlitpage\#\leanlitns.lemma_2_6}{\nolinkurl{lemma_2_6}}                                                                                                                                                                                           \\
      \cref{thm:downlinked_of_not_isEnd_left}                                 & \href{\leanrepo/blob/\leanrev/CGT/Misere/PFreeBlocking.lean\#L806}{\nolinkurl{PFree.downlinked_of_not_isEnd_left}}\par \href{\leanrepo/blob/\leanrev/CGT/Misere/PFreeBlocking.lean\#L977}{\nolinkurl{PFree.downlinked_of_not_isEnd_right}}                                                        & \href{\leanlitpage\#\leanlitns.lemma_2_7_left}{\nolinkurl{lemma_2_7_left}}\par \href{\leanlitpage\#\leanlitns.lemma_2_7_right}{\nolinkurl{lemma_2_7_right}}                                                                                                \\
      \cref{thm:misereGE_iff_promain_not_isEnd_left_right}                    & \href{\leanrepo/blob/\leanrev/CGT/Misere/PFreeBlocking.lean\#L1006}{\nolinkurl{PFree.misereGE_iff_promain_not_isEnd_left_right}}                                                                                                                                                                  & \href{\leanlitpage\#\leanlitns.theorem_2_8}{\nolinkurl{theorem_2_8}}                                                                                                                                                                                       \\
      \cref{thm:misereOutcome_ofPlayer_add_isEnd}                             & \href{\leanrepo/blob/\leanrev/CGT/Misere/PFreeBlocking.lean\#L52}{\nolinkurl{GameForm.misereOutcome_ofPlayer_add_isEnd}}                                                                                                                                                                          & \href{\leanlitpage\#\leanlitns.lemma_2_9}{\nolinkurl{lemma_2_9}}                                                                                                                                                                                           \\
      \cref{thm:misereOutcome_N_isEnd_NN}                                     & \href{\leanrepo/blob/\leanrev/CGT/Misere/PFreeBlocking.lean\#L352}{\nolinkurl{GameForm.misereOutcome_N_isEnd_NN}}                                                                                                                                                                                 & \href{\leanlitpage\#\leanlitns.lemma_2_10}{\nolinkurl{lemma_2_10}}                                                                                                                                                                                         \\
      \cref{PFreeBlocking.strong_iff_winsGoingFirst}                          & \href{\leanrepo/blob/\leanrev/CGT/Misere/PFreeBlocking.lean\#L433}{\nolinkurl{GameForm.PFreeBlocking.strong_iff_winsGoingFirst}}                                                                                                                                                                  & \href{\leanlitpage\#\leanlitns.lemma_2_11}{\nolinkurl{lemma_2_11}}                                                                                                                                                                                         \\
      \cref{thm:isEnd_right_zero_misereGE}                                    & \href{\leanrepo/blob/\leanrev/CGT/Misere/PFreeBlocking.lean\#L538}{\nolinkurl{GameForm.Blocking.isEnd_right_zero_misereGE}}                                                                                                                                                                       & \href{\leanlitpage\#\leanlitns.lemma_2_12}{\nolinkurl{lemma_2_12}}                                                                                                                                                                                         \\
      Mirror of \cref{thm:isEnd_right_zero_misereGE}                          & \href{\leanrepo/blob/\leanrev/CGT/Misere/PFreeBlocking.lean\#L570}{\nolinkurl{GameForm.Blocking.isEnd_left_misereGE_zero}}                                                                                                                                                                        & \href{\leanlitpage\#\leanlitns.lemma_2_12_mirror}{\nolinkurl{lemma_2_12_mirror}}                                                                                                                                                                           \\
      \cref{thm:reduction_plug_end_not_isEnd_left}                            & \href{\leanrepo/blob/\leanrev/CGT/Misere/PFreeBlocking.lean\#L590}{\nolinkurl{GameForm.Blocking.reduction_plug_end_not_isEnd_left}}                                                                                                                                                               & \href{\leanlitpage\#\leanlitns.lemma_2_13}{\nolinkurl{lemma_2_13}}                                                                                                                                                                                         \\
      Mirror of \cref{thm:reduction_plug_end_not_isEnd_left}                  & \href{\leanrepo/blob/\leanrev/CGT/Misere/PFreeBlocking.lean\#L655}{\nolinkurl{GameForm.Blocking.reduction_plug_end_not_isEnd_right}}                                                                                                                                                              & \href{\leanlitpage\#\leanlitns.lemma_2_13_mirror}{\nolinkurl{lemma_2_13_mirror}}                                                                                                                                                                           \\
      \cref{thm:misereGE_iff_promain_not_isEnd_left_left}                     & \href{\leanrepo/blob/\leanrev/CGT/Misere/PFreeBlocking.lean\#L1125}{\nolinkurl{PFree.misereGE_iff_promain_not_isEnd_left_left}}                                                                                                                                                                   & \href{\leanlitpage\#\leanlitns.lemma_2_14}{\nolinkurl{lemma_2_14}}                                                                                                                                                                                         \\
      Mirror of \cref{thm:misereGE_iff_promain_not_isEnd_left_left}           & \href{\leanrepo/blob/\leanrev/CGT/Misere/PFreeBlocking.lean\#L1164}{\nolinkurl{PFree.misereGE_iff_promain_not_isEnd_right_right}}                                                                                                                                                                 & \href{\leanlitpage\#\leanlitns.lemma_2_14_mirror}{\nolinkurl{lemma_2_14_mirror}}                                                                                                                                                                           \\
      \cref{def:dropRightEnds}                                                & \href{\leanrepo/blob/\leanrev/CGT/Misere/PFreeBlocking.lean\#L2215}{\nolinkurl{PFree.dropRightEnds}}                                                                                                                                                                                              &                                                                                                                                                                                                                                                            \\
      \cref{thm:misereEQ_dominated_not_isEnd_right}                           & \href{\leanrepo/blob/\leanrev/CGT/Misere/PFreeBlocking.lean\#L1280}{\nolinkurl{PFree.misereEQ_dominated_not_isEnd_right}}                                                                                                                                                                         & \href{\leanlitpage\#\leanlitns.lemma_2_16}{\nolinkurl{lemma_2_16}}                                                                                                                                                                                         \\
      Mirror of \cref{thm:misereEQ_dominated_not_isEnd_right}                 & \href{\leanrepo/blob/\leanrev/CGT/Misere/PFreeBlocking.lean\#L1313}{\nolinkurl{PFree.misereEQ_dominated_not_isEnd_left}}                                                                                                                                                                          & \href{\leanlitpage\#\leanlitns.lemma_2_16_mirror}{\nolinkurl{lemma_2_16_mirror}}                                                                                                                                                                           \\
      \cref{thm:zero_misereGE_iff}                                            & \href{\leanrepo/blob/\leanrev/CGT/Misere/PFreeBlocking.lean\#L1347}{\nolinkurl{PFree.zero_misereGE_iff}}                                                                                                                                                                                          & \href{\leanlitpage\#\leanlitns.lemma_2_17}{\nolinkurl{lemma_2_17}}                                                                                                                                                                                         \\
      Mirror of \cref{thm:zero_misereGE_iff}                                  & \href{\leanrepo/blob/\leanrev/CGT/Misere/PFreeBlocking.lean\#L1391}{\nolinkurl{PFree.misereGE_zero_iff}}                                                                                                                                                                                          & \href{\leanlitpage\#\leanlitns.lemma_2_17_mirror}{\nolinkurl{lemma_2_17_mirror}}                                                                                                                                                                           \\
      \cref{misereGE_intCast_of_forall_rightMoves}                            & \href{\leanrepo/blob/\leanrev/CGT/Misere/PFreeBlocking.lean\#L1757}{\nolinkurl{PFree.misereGE_intCast_of_forall_rightMoves}}                                                                                                                                                                      & \href{\leanlitpage\#\leanlitns.lemma_2_18}{\nolinkurl{lemma_2_18}}                                                                                                                                                                                         \\
      \cref{misereGE_neg_one_of_misereOutcome_L}                              & \href{\leanrepo/blob/\leanrev/CGT/Misere/PFreeBlocking.lean\#L1782}{\nolinkurl{PFree.misereGE_neg_one_of_misereOutcome_L}}                                                                                                                                                                        & \href{\leanlitpage\#\leanlitns.lemma_2_19}{\nolinkurl{lemma_2_19}}                                                                                                                                                                                         \\
      \cref{isEnd_left_misereEQ_neg_NTippingPoint}                            & \href{\leanrepo/blob/\leanrev/CGT/Misere/PFreeBlocking.lean\#L1813}{\nolinkurl{PFree.isEnd_left_misereEQ_neg_NTippingPoint}}                                                                                                                                                                      & \href{\leanlitpage\#\leanlitns.theorem_2_20}{\nolinkurl{theorem_2_20}}                                                                                                                                                                                     \\
      Mirror of \cref{isEnd_left_misereEQ_neg_NTippingPoint}                  & \href{\leanrepo/blob/\leanrev/CGT/Misere/PFreeBlocking.lean\#L1917}{\nolinkurl{PFree.isEnd_right_misereEQ_NTippingPoint}}                                                                                                                                                                         & \href{\leanlitpage\#\leanlitns.theorem_2_20_mirror}{\nolinkurl{theorem_2_20_mirror}}                                                                                                                                                                       \\
      \cref{thm:misereGE_of_int_le}                                           & \href{\leanrepo/blob/\leanrev/CGT/Misere/OutcomeStable.lean\#L204}{\nolinkurl{OutcomeStable.misereGE_of_int_le}}                                                                                                                                                                                  & \href{\leanlitpage\#\leanlitns.lemma_2_21}{\nolinkurl{lemma_2_21}}                                                                                                                                                                                         \\
      \cref{thm:misereGE_iff_promain}                                         & \href{\leanrepo/blob/\leanrev/CGT/Misere/PFreeBlocking.lean\#L1413}{\nolinkurl{PFree.misereGE_iff_promain}}                                                                                                                                                                                       & \href{\leanlitpage\#\leanlitns.theorem_2_22}{\nolinkurl{theorem_2_22}}                                                                                                                                                                                     \\
      \cref{thm:misereGE-decidable}                                           & \href{\leanrepo/blob/\leanrev/CGT/Misere/PFreeBlocking.lean\#L2339}{\nolinkurl{PFree.pfreeCompare}}                                                                                                                                                                                               & \href{\leanlitpage\#\leanlitns.corollary_2_23}{\nolinkurl{corollary_2_23}}                                                                                                                                                                                 \\
      \cref{misereEQ_bypassLeft_of_reversible}                                & \href{\leanrepo/blob/\leanrev/CGT/Misere/Hereditary/MaintenanceProviso.lean\#L501}{\nolinkurl{Form.Hereditary.misereEQ_bypassLeft_of_reversible}}                                                                                                                                                 & \href{\leanlitpage\#\leanlitns.lemma_3_1}{\nolinkurl{lemma_3_1}}                                                                                                                                                                                           \\
      \cref{bypass_left_mem_and_misereEQ}                                     & \href{\leanrepo/blob/\leanrev/CGT/Misere/PFree.lean\#L428}{\nolinkurl{PFreeSubset.bypass_mem_of_misereEQ}}                                                                                                                                                                                        & \href{\leanlitpage\#\leanlitns.lemma_3_2}{\nolinkurl{lemma_3_2}}                                                                                                                                                                                           \\
      \cref{misereEQ_substitute_left_end}                                     & \href{\leanrepo/blob/\leanrev/CGT/Misere/PFreeBlocking.lean\#L2063}{\nolinkurl{PFree.misereEQ_substitute_left_end}}                                                                                                                                                                               & \href{\leanlitpage\#\leanlitns.lemma_3_3}{\nolinkurl{lemma_3_3}}                                                                                                                                                                                           \\
      \cref{treeSize}                                                         & \href{\leanrepo/blob/\leanrev/CGT/Form/Short/TreeSize.lean\#L34}{\nolinkurl{Form.treeSize}}                                                                                                                                                                                                       & \href{\leanlitpage\#\leanlitns.definition_3_4}{\nolinkurl{definition_3_4}}                                                                                                                                                                                 \\
      \cref{treeSize_neg_natCast_lt_of_misereEQ_of_ne}                        & \href{\leanrepo/blob/\leanrev/CGT/Misere/PFreeBlocking/Canonical.lean\#L49}{\nolinkurl{PFree.treeSize_neg_natCast_lt_of_misereEQ_of_ne}}                                                                                                                                                          & \href{\leanlitpage\#\leanlitns.lemma_3_5}{\nolinkurl{lemma_3_5}}                                                                                                                                                                                           \\
      \cref{localStep}                                                        & \href{\leanrepo/blob/\leanrev/CGT/Misere/PFreeBlocking/CanonicalReduction.lean\#L29}{\nolinkurl{PFree.LocalStep}}                                                                                                                                                                                 & \href{\leanlitpage\#\leanlitns.definition_3_6}{\nolinkurl{definition_3_6}}                                                                                                                                                                                 \\
      \cref{LocalStep.treeSize_lt}                                            & \href{\leanrepo/blob/\leanrev/CGT/Misere/PFreeBlocking/CanonicalReduction.lean\#L101}{\nolinkurl{PFree.LocalStep.treeSize_lt}}                                                                                                                                                                    & \href{\leanlitpage\#\leanlitns.lemma_3_7}{\nolinkurl{lemma_3_7}}                                                                                                                                                                                           \\
      \cref{option_equivalent}                                                & \href{\leanrepo/blob/\leanrev/CGT/Misere/PFreeBlocking/Canonical.lean\#L208}{\nolinkurl{PFree.IsWeaklyLocallyCanonical.option_equivalent}}                                                                                                                                                        & \href{\leanlitpage\#\leanlitns.lemma_3_8}{\nolinkurl{lemma_3_8}}                                                                                                                                                                                           \\
      \cref{IsCanonical.eq_of_misereEQ}                                       & \href{\leanrepo/blob/\leanrev/CGT/Misere/PFreeBlocking/Canonical.lean\#L548}{\nolinkurl{PFree.IsCanonical.eq_of_misereEQ}}                                                                                                                                                                        & \href{\leanlitpage\#\leanlitns.theorem_3_9}{\nolinkurl{theorem_3_9}}                                                                                                                                                                                       \\
      \cref{exists_simplest}                                                  & \href{\leanrepo/blob/\leanrev/CGT/Misere/PFreeBlocking/Canonical.lean\#L1157}{\nolinkurl{PFree.exists_simplest}}                                                                                                                                                                                  & \href{\leanlitpage\#\leanlitns.corollary_3_10}{\nolinkurl{corollary_3_10}}                                                                                                                                                                                 \\
      \cref{misereGE_pfree_iff_of_subset}                                     & \href{\leanrepo/blob/\leanrev/CGT/Misere/PFreeBlocking.lean\#L1728}{\nolinkurl{PFree.misereGE_pfree_iff_of_subset}}                                                                                                                                                                               & \href{\leanlitpage\#\leanlitns.lemma_3_11}{\nolinkurl{lemma_3_11}}                                                                                                                                                                                         \\
      \cref{exists_isCanonical_mem_pfreeSubset}                               & \href{\leanrepo/blob/\leanrev/CGT/Misere/PFreeBlocking/Canonical.lean\#L1104}{\nolinkurl{PFree.exists_isCanonical_mem_pfreeSubset}}                                                                                                                                                               & \href{\leanlitpage\#\leanlitns.theorem_3_12}{\nolinkurl{theorem_3_12}}                                                                                                                                                                                     \\
      \cref{exists_pfreeUniversalClosure_one_misereEQ}                        & \href{\leanrepo/blob/\leanrev/CGT/Misere/PFreeBlocking/Canonical.lean\#L1132}{\nolinkurl{PFree.exists_pfreeUniversalClosure_one_misereEQ}}                                                                                                                                                        & \href{\leanlitpage\#\leanlitns.corollary_3_13}{\nolinkurl{corollary_3_13}}                                                                                                                                                                                 \\
      \bottomrule
    \end{longtable}
  }

\end{document}

%% file: day3.tex
\pgfsetcolor{black}
% Edge: 0 -- 6
\draw [] (36.984bp,322.88bp) .. controls (43.982bp,334.02bp) and (53.32bp,348.87bp)  .. (60.442bp,360.2bp);
% Edge: 6 -- 1
\draw [] (71.0bp,396.3bp) .. controls (71.0bp,407.15bp) and (71.0bp,421.08bp)  .. (71.0bp,431.9bp);
% Edge: 1 -- 2
\draw [] (71.0bp,468.3bp) .. controls (71.0bp,479.15bp) and (71.0bp,493.08bp)  .. (71.0bp,503.9bp);
% Edge: 2 -- 3
\draw [] (71.0bp,540.3bp) .. controls (71.0bp,551.15bp) and (71.0bp,565.08bp)  .. (71.0bp,575.9bp);
% Edge: 4 -- 5
\draw [] (71.0bp,180.3bp) .. controls (71.0bp,191.15bp) and (71.0bp,205.08bp)  .. (71.0bp,215.9bp);
% Edge: 5 -- 0
\draw [] (60.573bp,251.59bp) .. controls (53.457bp,262.91bp) and (44.083bp,277.82bp)  .. (37.05bp,289.01bp);
% Edge: 5 -- 7
\draw [] (81.427bp,251.59bp) .. controls (88.441bp,262.75bp) and (97.649bp,277.4bp)  .. (104.65bp,288.53bp);
% Edge: 7 -- 6
\draw [] (104.57bp,323.59bp) .. controls (97.559bp,334.75bp) and (88.351bp,349.4bp)  .. (81.353bp,360.53bp);
% Edge: 8 -- 4
\draw [] (71.0bp,108.3bp) .. controls (71.0bp,119.15bp) and (71.0bp,133.08bp)  .. (71.0bp,143.9bp);
% Edge: 9 -- 8
\draw [] (71.0bp,36.303bp) .. controls (71.0bp,47.154bp) and (71.0bp,61.083bp)  .. (71.0bp,71.896bp);
% Node: 0
\begin{scope}
  \definecolor{strokecol}{rgb}{0.0,0.0,0.0};
  \pgfsetstrokecolor{strokecol}
  \draw (27.0bp,306.0bp) ellipse (27.0bp and 18.0bp);
  \draw (27.0bp,306.0bp) node {$0$};
\end{scope}
% Node: 6
\begin{scope}
  \definecolor{strokecol}{rgb}{0.0,0.0,0.0};
  \pgfsetstrokecolor{strokecol}
  \draw (71.0bp,378.0bp) ellipse (42.79bp and 18.0bp);
  \draw (71.0bp,378.0bp) node {$\left\{-2 \mid 1\right\}$};
\end{scope}
% Node: 1
\begin{scope}
  \definecolor{strokecol}{rgb}{0.0,0.0,0.0};
  \pgfsetstrokecolor{strokecol}
  \draw (71.0bp,450.0bp) ellipse (27.0bp and 18.0bp);
  \draw (71.0bp,450.0bp) node {$-1$};
\end{scope}
% Node: 2
\begin{scope}
  \definecolor{strokecol}{rgb}{0.0,0.0,0.0};
  \pgfsetstrokecolor{strokecol}
  \draw (71.0bp,522.0bp) ellipse (27.0bp and 18.0bp);
  \draw (71.0bp,522.0bp) node {$-2$};
\end{scope}
% Node: 3
\begin{scope}
  \definecolor{strokecol}{rgb}{0.0,0.0,0.0};
  \pgfsetstrokecolor{strokecol}
  \draw (71.0bp,594.0bp) ellipse (27.0bp and 18.0bp);
  \draw (71.0bp,594.0bp) node {$-3$};
\end{scope}
% Node: 4
\begin{scope}
  \definecolor{strokecol}{rgb}{0.0,0.0,0.0};
  \pgfsetstrokecolor{strokecol}
  \draw (71.0bp,162.0bp) ellipse (27.0bp and 18.0bp);
  \draw (71.0bp,162.0bp) node {$1$};
\end{scope}
% Node: 5
\begin{scope}
  \definecolor{strokecol}{rgb}{0.0,0.0,0.0};
  \pgfsetstrokecolor{strokecol}
  \draw (71.0bp,234.0bp) ellipse (42.79bp and 18.0bp);
  \draw (71.0bp,234.0bp) node {$\left\{-1 \mid 2\right\}$};
\end{scope}
% Node: 7
\begin{scope}
  \definecolor{strokecol}{rgb}{0.0,0.0,0.0};
  \pgfsetstrokecolor{strokecol}
  \draw (115.0bp,306.0bp) ellipse (42.79bp and 18.0bp);
  \draw (115.0bp,306.0bp) node {$\left\{-2 \mid 2\right\}$};
\end{scope}
% Node: 8
\begin{scope}
  \definecolor{strokecol}{rgb}{0.0,0.0,0.0};
  \pgfsetstrokecolor{strokecol}
  \draw (71.0bp,90.0bp) ellipse (27.0bp and 18.0bp);
  \draw (71.0bp,90.0bp) node {$2$};
\end{scope}
% Node: 9
\begin{scope}
  \definecolor{strokecol}{rgb}{0.0,0.0,0.0};
  \pgfsetstrokecolor{strokecol}
  \draw (71.0bp,18.0bp) ellipse (27.0bp and 18.0bp);
  \draw (71.0bp,18.0bp) node {$3$};
\end{scope}

%% file: day4.tex
\begin{scope}
  \pgfsetstrokecolor{black}
  \definecolor{strokecol}{rgb}{1.0,1.0,1.0};
  \pgfsetstrokecolor{strokecol}
  \definecolor{fillcol}{rgb}{1.0,1.0,1.0};
  \pgfsetfillcolor{fillcol}
  \filldraw (0.0bp,0.0bp) -- (0.0bp,1044.0bp) -- (261.79bp,1044.0bp) -- (261.79bp,0.0bp) -- cycle;
\end{scope}
\begin{scope}
  \pgfsetstrokecolor{black}
  \definecolor{strokecol}{rgb}{1.0,1.0,1.0};
  \pgfsetstrokecolor{strokecol}
  \definecolor{fillcol}{rgb}{1.0,1.0,1.0};
  \pgfsetfillcolor{fillcol}
  \filldraw (0.0bp,0.0bp) -- (0.0bp,1044.0bp) -- (261.79bp,1044.0bp) -- (261.79bp,0.0bp) -- cycle;
\end{scope}
\begin{scope}
  \pgfsetstrokecolor{black}
  \definecolor{strokecol}{rgb}{1.0,1.0,1.0};
  \pgfsetstrokecolor{strokecol}
  \definecolor{fillcol}{rgb}{1.0,1.0,1.0};
  \pgfsetfillcolor{fillcol}
  \filldraw (0.0bp,0.0bp) -- (0.0bp,1044.0bp) -- (261.79bp,1044.0bp) -- (261.79bp,0.0bp) -- cycle;
\end{scope}
\begin{scope}
  \pgfsetstrokecolor{black}
  \definecolor{strokecol}{rgb}{1.0,1.0,1.0};
  \pgfsetstrokecolor{strokecol}
  \definecolor{fillcol}{rgb}{1.0,1.0,1.0};
  \pgfsetfillcolor{fillcol}
  \filldraw (0.0bp,0.0bp) -- (0.0bp,1044.0bp) -- (261.79bp,1044.0bp) -- (261.79bp,0.0bp) -- cycle;
\end{scope}
\begin{scope}
  \pgfsetstrokecolor{black}
  \definecolor{strokecol}{rgb}{1.0,1.0,1.0};
  \pgfsetstrokecolor{strokecol}
  \definecolor{fillcol}{rgb}{1.0,1.0,1.0};
  \pgfsetfillcolor{fillcol}
  \filldraw (0.0bp,0.0bp) -- (0.0bp,1044.0bp) -- (261.79bp,1044.0bp) -- (261.79bp,0.0bp) -- cycle;
\end{scope}
\begin{scope}
  \pgfsetstrokecolor{black}
  \definecolor{strokecol}{rgb}{1.0,1.0,1.0};
  \pgfsetstrokecolor{strokecol}
  \definecolor{fillcol}{rgb}{1.0,1.0,1.0};
  \pgfsetfillcolor{fillcol}
  \filldraw (0.0bp,0.0bp) -- (0.0bp,1044.0bp) -- (261.79bp,1044.0bp) -- (261.79bp,0.0bp) -- cycle;
\end{scope}
\begin{scope}
  \pgfsetstrokecolor{black}
  \definecolor{strokecol}{rgb}{1.0,1.0,1.0};
  \pgfsetstrokecolor{strokecol}
  \definecolor{fillcol}{rgb}{1.0,1.0,1.0};
  \pgfsetfillcolor{fillcol}
  \filldraw (0.0bp,0.0bp) -- (0.0bp,1044.0bp) -- (261.79bp,1044.0bp) -- (261.79bp,0.0bp) -- cycle;
\end{scope}
\begin{scope}
  \pgfsetstrokecolor{black}
  \definecolor{strokecol}{rgb}{1.0,1.0,1.0};
  \pgfsetstrokecolor{strokecol}
  \definecolor{fillcol}{rgb}{1.0,1.0,1.0};
  \pgfsetfillcolor{fillcol}
  \filldraw (0.0bp,0.0bp) -- (0.0bp,1044.0bp) -- (261.79bp,1044.0bp) -- (261.79bp,0.0bp) -- cycle;
\end{scope}
\begin{scope}
  \pgfsetstrokecolor{black}
  \definecolor{strokecol}{rgb}{1.0,1.0,1.0};
  \pgfsetstrokecolor{strokecol}
  \definecolor{fillcol}{rgb}{1.0,1.0,1.0};
  \pgfsetfillcolor{fillcol}
  \filldraw (0.0bp,0.0bp) -- (0.0bp,1044.0bp) -- (261.79bp,1044.0bp) -- (261.79bp,0.0bp) -- cycle;
\end{scope}
\begin{scope}
  \pgfsetstrokecolor{black}
  \definecolor{strokecol}{rgb}{1.0,1.0,1.0};
  \pgfsetstrokecolor{strokecol}
  \definecolor{fillcol}{rgb}{1.0,1.0,1.0};
  \pgfsetfillcolor{fillcol}
  \filldraw (0.0bp,0.0bp) -- (0.0bp,1044.0bp) -- (261.79bp,1044.0bp) -- (261.79bp,0.0bp) -- cycle;
\end{scope}
\begin{scope}
  \pgfsetstrokecolor{black}
  \definecolor{strokecol}{rgb}{1.0,1.0,1.0};
  \pgfsetstrokecolor{strokecol}
  \definecolor{fillcol}{rgb}{1.0,1.0,1.0};
  \pgfsetfillcolor{fillcol}
  \filldraw (0.0bp,0.0bp) -- (0.0bp,1044.0bp) -- (261.79bp,1044.0bp) -- (261.79bp,0.0bp) -- cycle;
\end{scope}
\begin{scope}
  \pgfsetstrokecolor{black}
  \definecolor{strokecol}{rgb}{1.0,1.0,1.0};
  \pgfsetstrokecolor{strokecol}
  \definecolor{fillcol}{rgb}{1.0,1.0,1.0};
  \pgfsetfillcolor{fillcol}
  \filldraw (0.0bp,0.0bp) -- (0.0bp,1044.0bp) -- (261.79bp,1044.0bp) -- (261.79bp,0.0bp) -- cycle;
\end{scope}
\begin{scope}
  \pgfsetstrokecolor{black}
  \definecolor{strokecol}{rgb}{1.0,1.0,1.0};
  \pgfsetstrokecolor{strokecol}
  \definecolor{fillcol}{rgb}{1.0,1.0,1.0};
  \pgfsetfillcolor{fillcol}
  \filldraw (0.0bp,0.0bp) -- (0.0bp,1044.0bp) -- (261.79bp,1044.0bp) -- (261.79bp,0.0bp) -- cycle;
\end{scope}
\begin{scope}
  \pgfsetstrokecolor{black}
  \definecolor{strokecol}{rgb}{1.0,1.0,1.0};
  \pgfsetstrokecolor{strokecol}
  \definecolor{fillcol}{rgb}{1.0,1.0,1.0};
  \pgfsetfillcolor{fillcol}
  \filldraw (0.0bp,0.0bp) -- (0.0bp,1044.0bp) -- (261.79bp,1044.0bp) -- (261.79bp,0.0bp) -- cycle;
\end{scope}
\begin{scope}
  \pgfsetstrokecolor{black}
  \definecolor{strokecol}{rgb}{1.0,1.0,1.0};
  \pgfsetstrokecolor{strokecol}
  \definecolor{fillcol}{rgb}{1.0,1.0,1.0};
  \pgfsetfillcolor{fillcol}
  \filldraw (0.0bp,0.0bp) -- (0.0bp,1044.0bp) -- (261.79bp,1044.0bp) -- (261.79bp,0.0bp) -- cycle;
\end{scope}
\pgfsetcolor{black}
% Edge: 0 -- 1
\draw [] (115.0bp,36.303bp) .. controls (115.0bp,47.154bp) and (115.0bp,61.083bp)  .. (115.0bp,71.896bp);
% Edge: 1 -- 2
\draw [] (115.0bp,108.3bp) .. controls (115.0bp,119.15bp) and (115.0bp,133.08bp)  .. (115.0bp,143.9bp);
% Edge: 2 -- 3
\draw [] (115.0bp,180.3bp) .. controls (115.0bp,191.15bp) and (115.0bp,205.08bp)  .. (115.0bp,215.9bp);
% Edge: 3 -- 4
\draw [] (115.0bp,252.3bp) .. controls (115.0bp,263.15bp) and (115.0bp,277.08bp)  .. (115.0bp,287.9bp);
% Edge: 4 -- 5
\draw [] (104.35bp,323.95bp) .. controls (97.227bp,335.27bp) and (87.921bp,350.08bp)  .. (80.95bp,361.17bp);
% Edge: 4 -- 6
\draw [] (125.65bp,323.95bp) .. controls (132.57bp,334.95bp) and (141.55bp,349.24bp)  .. (148.45bp,360.21bp);
% Edge: 5 -- 7
\draw [] (71.0bp,396.3bp) .. controls (71.0bp,407.15bp) and (71.0bp,421.08bp)  .. (71.0bp,431.9bp);
% Edge: 6 -- 7
\draw [] (139.91bp,394.19bp) .. controls (125.25bp,405.85bp) and (105.09bp,421.89bp)  .. (90.361bp,433.6bp);
% Edge: 6 -- 8
\draw [] (162.96bp,396.3bp) .. controls (165.44bp,407.15bp) and (168.62bp,421.08bp)  .. (171.09bp,431.9bp);
% Edge: 7 -- 9
\draw [] (60.573bp,467.59bp) .. controls (53.457bp,478.91bp) and (44.083bp,493.82bp)  .. (37.05bp,505.01bp);
% Edge: 7 -- 10
\draw [] (81.427bp,467.59bp) .. controls (88.441bp,478.75bp) and (97.649bp,493.4bp)  .. (104.65bp,504.53bp);
% Edge: 8 -- 10
\draw [] (161.08bp,467.24bp) .. controls (151.39bp,478.54bp) and (138.52bp,493.56bp)  .. (128.84bp,504.85bp);
% Edge: 8 -- 11
\draw [] (185.43bp,467.59bp) .. controls (192.44bp,478.75bp) and (201.65bp,493.4bp)  .. (208.65bp,504.53bp);
% Edge: 9 -- 12
\draw [] (36.984bp,538.88bp) .. controls (43.982bp,550.02bp) and (53.32bp,564.87bp)  .. (60.442bp,576.2bp);
% Edge: 10 -- 12
\draw [] (104.57bp,539.59bp) .. controls (97.559bp,550.75bp) and (88.351bp,565.4bp)  .. (81.353bp,576.53bp);
% Edge: 10 -- 13
\draw [] (128.92bp,539.24bp) .. controls (138.61bp,550.54bp) and (151.48bp,565.56bp)  .. (161.16bp,576.85bp);
% Edge: 11 -- 13
\draw [] (208.57bp,539.59bp) .. controls (201.56bp,550.75bp) and (192.35bp,565.4bp)  .. (185.35bp,576.53bp);
% Edge: 12 -- 14
\draw [] (71.0bp,612.3bp) .. controls (71.0bp,623.15bp) and (71.0bp,637.08bp)  .. (71.0bp,647.9bp);
% Edge: 12 -- 15
\draw [] (90.095bp,610.19bp) .. controls (104.75bp,621.85bp) and (124.91bp,637.89bp)  .. (139.64bp,649.6bp);
% Edge: 13 -- 15
\draw [] (171.04bp,612.3bp) .. controls (168.56bp,623.15bp) and (165.38bp,637.08bp)  .. (162.91bp,647.9bp);
% Edge: 14 -- 16
\draw [] (80.984bp,682.88bp) .. controls (87.982bp,694.02bp) and (97.32bp,708.87bp)  .. (104.44bp,720.2bp);
% Edge: 15 -- 16
\draw [] (148.57bp,683.59bp) .. controls (141.66bp,694.59bp) and (132.62bp,708.97bp)  .. (125.66bp,720.04bp);
% Edge: 16 -- 17
\draw [] (115.0bp,756.3bp) .. controls (115.0bp,767.15bp) and (115.0bp,781.08bp)  .. (115.0bp,791.9bp);
% Edge: 17 -- 18
\draw [] (115.0bp,828.3bp) .. controls (115.0bp,839.15bp) and (115.0bp,853.08bp)  .. (115.0bp,863.9bp);
% Edge: 18 -- 19
\draw [] (115.0bp,900.3bp) .. controls (115.0bp,911.15bp) and (115.0bp,925.08bp)  .. (115.0bp,935.9bp);
% Edge: 19 -- 20
\draw [] (115.0bp,972.3bp) .. controls (115.0bp,983.15bp) and (115.0bp,997.08bp)  .. (115.0bp,1007.9bp);
% Node: 0
\begin{scope}
  \definecolor{strokecol}{rgb}{0.0,0.0,0.0};
  \pgfsetstrokecolor{strokecol}
  \draw (115.0bp,18.0bp) ellipse (27.0bp and 18.0bp);
  \draw (115.0bp,18.0bp) node {$4$};
\end{scope}
% Node: 1
\begin{scope}
  \definecolor{strokecol}{rgb}{0.0,0.0,0.0};
  \pgfsetstrokecolor{strokecol}
  \draw (115.0bp,90.0bp) ellipse (27.0bp and 18.0bp);
  \draw (115.0bp,90.0bp) node {$3$};
\end{scope}
% Node: 2
\begin{scope}
  \definecolor{strokecol}{rgb}{0.0,0.0,0.0};
  \pgfsetstrokecolor{strokecol}
  \draw (115.0bp,162.0bp) ellipse (27.0bp and 18.0bp);
  \draw (115.0bp,162.0bp) node {$2$};
\end{scope}
% Node: 3
\begin{scope}
  \definecolor{strokecol}{rgb}{0.0,0.0,0.0};
  \pgfsetstrokecolor{strokecol}
  \draw (115.0bp,234.0bp) ellipse (39.63bp and 18.0bp);
  \draw (115.0bp,234.0bp) node {$\left\{0 \mid 3\right\}$};
\end{scope}
% Node: 4
\begin{scope}
  \definecolor{strokecol}{rgb}{0.0,0.0,0.0};
  \pgfsetstrokecolor{strokecol}
  \draw (115.0bp,306.0bp) ellipse (64.89bp and 18.0bp);
  \draw (115.0bp,306.0bp) node {$\left\{\left\{-2 \mid 1\right\} \mid 3\right\}$};
\end{scope}
% Node: 5
\begin{scope}
  \definecolor{strokecol}{rgb}{0.0,0.0,0.0};
  \pgfsetstrokecolor{strokecol}
  \draw (71.0bp,378.0bp) ellipse (27.0bp and 18.0bp);
  \draw (71.0bp,378.0bp) node {$1$};
\end{scope}
% Node: 6
\begin{scope}
  \definecolor{strokecol}{rgb}{0.0,0.0,0.0};
  \pgfsetstrokecolor{strokecol}
  \draw (159.0bp,378.0bp) ellipse (42.79bp and 18.0bp);
  \draw (159.0bp,378.0bp) node {$\left\{-1 \mid 3\right\}$};
\end{scope}
% Node: 7
\begin{scope}
  \definecolor{strokecol}{rgb}{0.0,0.0,0.0};
  \pgfsetstrokecolor{strokecol}
  \draw (71.0bp,450.0bp) ellipse (42.79bp and 18.0bp);
  \draw (71.0bp,450.0bp) node {$\left\{-1 \mid 2\right\}$};
\end{scope}
% Node: 8
\begin{scope}
  \definecolor{strokecol}{rgb}{0.0,0.0,0.0};
  \pgfsetstrokecolor{strokecol}
  \draw (175.0bp,450.0bp) ellipse (42.79bp and 18.0bp);
  \draw (175.0bp,450.0bp) node {$\left\{-2 \mid 3\right\}$};
\end{scope}
% Node: 9
\begin{scope}
  \definecolor{strokecol}{rgb}{0.0,0.0,0.0};
  \pgfsetstrokecolor{strokecol}
  \draw (27.0bp,522.0bp) ellipse (27.0bp and 18.0bp);
  \draw (27.0bp,522.0bp) node {$0$};
\end{scope}
% Node: 10
\begin{scope}
  \definecolor{strokecol}{rgb}{0.0,0.0,0.0};
  \pgfsetstrokecolor{strokecol}
  \draw (115.0bp,522.0bp) ellipse (42.79bp and 18.0bp);
  \draw (115.0bp,522.0bp) node {$\left\{-2 \mid 2\right\}$};
\end{scope}
% Node: 11
\begin{scope}
  \definecolor{strokecol}{rgb}{0.0,0.0,0.0};
  \pgfsetstrokecolor{strokecol}
  \draw (219.0bp,522.0bp) ellipse (42.79bp and 18.0bp);
  \draw (219.0bp,522.0bp) node {$\left\{-3 \mid 3\right\}$};
\end{scope}
% Node: 12
\begin{scope}
  \definecolor{strokecol}{rgb}{0.0,0.0,0.0};
  \pgfsetstrokecolor{strokecol}
  \draw (71.0bp,594.0bp) ellipse (42.79bp and 18.0bp);
  \draw (71.0bp,594.0bp) node {$\left\{-2 \mid 1\right\}$};
\end{scope}
% Node: 13
\begin{scope}
  \definecolor{strokecol}{rgb}{0.0,0.0,0.0};
  \pgfsetstrokecolor{strokecol}
  \draw (175.0bp,594.0bp) ellipse (42.79bp and 18.0bp);
  \draw (175.0bp,594.0bp) node {$\left\{-3 \mid 2\right\}$};
\end{scope}
% Node: 14
\begin{scope}
  \definecolor{strokecol}{rgb}{0.0,0.0,0.0};
  \pgfsetstrokecolor{strokecol}
  \draw (71.0bp,666.0bp) ellipse (27.0bp and 18.0bp);
  \draw (71.0bp,666.0bp) node {$-1$};
\end{scope}
% Node: 15
\begin{scope}
  \definecolor{strokecol}{rgb}{0.0,0.0,0.0};
  \pgfsetstrokecolor{strokecol}
  \draw (159.0bp,666.0bp) ellipse (42.79bp and 18.0bp);
  \draw (159.0bp,666.0bp) node {$\left\{-3 \mid 1\right\}$};
\end{scope}
% Node: 16
\begin{scope}
  \definecolor{strokecol}{rgb}{0.0,0.0,0.0};
  \pgfsetstrokecolor{strokecol}
  \draw (115.0bp,738.0bp) ellipse (68.04bp and 18.0bp);
  \draw (115.0bp,738.0bp) node {$\left\{-3 \mid \left\{-1 \mid 2\right\}\right\}$};
\end{scope}
% Node: 17
\begin{scope}
  \definecolor{strokecol}{rgb}{0.0,0.0,0.0};
  \pgfsetstrokecolor{strokecol}
  \draw (115.0bp,810.0bp) ellipse (42.79bp and 18.0bp);
  \draw (115.0bp,810.0bp) node {$\left\{-3 \mid 0\right\}$};
\end{scope}
% Node: 18
\begin{scope}
  \definecolor{strokecol}{rgb}{0.0,0.0,0.0};
  \pgfsetstrokecolor{strokecol}
  \draw (115.0bp,882.0bp) ellipse (27.0bp and 18.0bp);
  \draw (115.0bp,882.0bp) node {$-2$};
\end{scope}
% Node: 19
\begin{scope}
  \definecolor{strokecol}{rgb}{0.0,0.0,0.0};
  \pgfsetstrokecolor{strokecol}
  \draw (115.0bp,954.0bp) ellipse (27.0bp and 18.0bp);
  \draw (115.0bp,954.0bp) node {$-3$};
\end{scope}
% Node: 20
\begin{scope}
  \definecolor{strokecol}{rgb}{0.0,0.0,0.0};
  \pgfsetstrokecolor{strokecol}
  \draw (115.0bp,1026.0bp) ellipse (27.0bp and 18.0bp);
  \draw (115.0bp,1026.0bp) node {$-4$};
\end{scope}